\documentclass[11pt]{article}
\usepackage{amsmath,amssymb,indentfirst,tikz,float}
\usepackage[psdextra,bookmarksnumbered,bookmarksopen,pdfusetitle,
  colorlinks,linkcolor=blue!65!black,citecolor=blue!65!black]{hyperref}
\allowdisplaybreaks

\newtheorem{theo}{Theorem}[section]
\newtheorem{lem}[theo]{Lemma}
\newtheorem{conj}[theo]{Conjecture}
\newtheorem{coro}[theo]{Corollary}

\def\qed{\hfill \rule{4pt}{7pt}}
\def\pf{\noindent {\it Proof.} }
\definecolor{Dred}{RGB}{200,35,45}

\title{On independent domination of graphs\\with bounded maximum degree}
\author{Qing Cui\footnote{E-mail:
cui@nuaa.edu.cn (Corresponding author).}\\
Yiyang Lu\footnote{E-mail:
yiyanglu@nuaa.edu.cn.}\\
\smallskip\\
School of Mathematics\\
Nanjing University of Aeronautics and Astronautics\\
Nanjing 210016, P.R. China}
\date{}

\begin{document}
\pdfbookmark[1]{Abstract}{abstract}
\maketitle

\begin{abstract}
A set $I$ of vertices of a graph $G$ is an independent
dominating set of $G$ if no two vertices in $I$ are adjacent and
every vertex in $V(G)\setminus I$ has at least one neighbor in $I$.
The independent domination number of $G$, denoted by $i(G)$,
is the minimum cardinality of an independent dominating set of $G$.
Let $\Delta\ge 3$ be an integer, and let $G$ be a graph of order $n$
and size $m$ with maximum degree at most $\Delta$ and no component
isomorphic to $K_{\Delta,\Delta}$.
Very recently, Rautenbach and Schwartze proved that
$i(G)\le n-m/(\Delta-1/2+1/(2\Delta))$
and conjectured the stronger bound
$i(G)\le n-m/(\Delta-1/2)$.
In this paper, we prove this conjecture and characterize all graphs
attaining equality.
For $\Delta=3$, equality holds if and only if every nontrivial
component of $G$ is isomorphic to the pentagonal prism
$C_5\square K_2$ or to a specific nonregular graph of order $14$.
For $\Delta=4$, equality holds if and only if every nontrivial
component of $G$ is isomorphic to the $4$-regular graph
$C_7[\overline{K_2}]$, which is obtained from a $7$-cycle by replacing
each vertex with a pair of nonadjacent vertices and joining consecutive
pairs by all four possible edges.
For $\Delta\ge 5$, we further prove that
$i(G)\le n-m/(\Delta-5/9)$,
which implies that the conjectured bound is attained if and only if
$G$ is edgeless.
\end{abstract}



\newpage

\section{Introduction}

All graphs considered here are finite, undirected and simple.
For a graph $G$, let $V(G)$ and $E(G)$ denote its vertex set and edge set, respectively.
We write $n=n(G)=|V(G)|$ and $m=m(G)=|E(G)|$ for the order and size of $G$, respectively.
A graph $G$ is \emph{edgeless} if $E(G)=\emptyset$.
For any $v\in V(G)$, let $N_G(v)$, $N_G[v]=N_G(v)\cup\{v\}$ and $d_G(v)=|N_G(v)|$
denote the open neighborhood, the closed neighborhood and the degree of $v$ in $G$, respectively.
We may omit the subscript $G$ when there is no ambiguity.
We say that $v$ \emph{sees} $w$ if $vw\in E(G)$.
For $S\subseteq V(G)$, let $G[S]$ be the subgraph of $G$ induced by $S$
and let $N[S]=\bigcup_{v\in S}N_G[v]$.
For $A\subseteq V(G)$, we write
\begin{align}
N_A(v)=N_G(v)\cap A,\qquad d_A(v)=|N_A(v)|,\qquad
 N_A(S)=\bigcup_{v\in S}N_A(v). \notag
\end{align}
We call $N_A(v)$ the \emph{$A$-neighborhood} of $v$ and its members the \emph{$A$-neighbors} of $v$.
Thus $N_A(S)$ consists of the vertices in $A$ adjacent to at least one vertex in $S$.

Let $\delta(G)$ and $\Delta(G)$ denote the minimum and maximum degrees of $G$, respectively,
and let $n_j(G)$ be the number of vertices of degree $j$ in $G$.
If $V(G)=\emptyset$, we put $\delta(G)=\Delta(G)=0$.
Throughout this paper, $\Delta$ denotes an integer upper bound on $\Delta(G)$.
In particular, we do not require $\Delta(G)=\Delta$.
A graph $G$ is called \emph{$\Delta$-regular} if every vertex of $G$ has degree $\Delta$.
A graph is \emph{cubic} if it is $3$-regular, and \emph{subcubic} if it has maximum degree at most three.
A vertex of degree zero is \emph{isolated}, and a vertex of degree one is a \emph{leaf}.
We denote by $C_t$ and $K_t$ the cycle and the complete graph of order $t$, respectively,
and by $K_{a,b}$ the complete bipartite graph with part sizes $a$ and $b$.
We write $G\cong H$ if $G$ and $H$ are isomorphic.
A subgraph of $G$ isomorphic to $H$ is called a \emph{copy} of $H$ in $G$.
An induced subgraph isomorphic to $H$ is an \emph{induced copy} of $H$.
A component isomorphic to $H$ is an \emph{$H$-component}.
A component is \emph{nontrivial} if it contains an edge.

A vertex dominates itself and its neighbors. A set $D\subseteq V(G)$ \emph{dominates}
a set $S\subseteq V(G)$ if $S\subseteq N[D]$.
In particular, $D$ is a \emph{dominating set} of $G$ if $N[D]=V(G)$.
A set of pairwise nonadjacent vertices is called an \emph{independent set}.
An \emph{independent dominating set} of $G$ is a dominating set of $G$ which is independent.
Note that an independent set $I$ is a dominating set if and only if it is maximal under inclusion.
Indeed, a vertex outside $I$ can be added to $I$ while preserving independence
if and only if it has no neighbor in $I$.
The \emph{independent domination number} of $G$, denoted by $i(G)$,
is the minimum cardinality of an independent dominating set of $G$.
It follows immediately from the definition that $i(G)$ is
additive over the components of $G$.
We refer the readers to~\cite{BC79,CH74,FIJR25,GH13,HHH23,KST21} for background
and further results on independent domination.

Suppose that $\Delta(G)\le\Delta$ and $\Delta>0$, and let $I$ be a minimum independent
dominating set of $G$. Every edge has an endpoint in $J=V(G)\setminus I$,
since $I$ is independent. Thus
\begin{align}
m\le\sum_{x\in J}d_G(x)\le\Delta |J|=\Delta(n-i(G)), \notag
\end{align}
and hence
\begin{align}
i(G)\le n-\frac m\Delta. \notag
\end{align}
Rautenbach and Schwartze~\cite{RS26} observed that for $\Delta=\Delta(G)>0$,
equality holds if and only if every nontrivial component of $G$ is
isomorphic to $K_{\Delta,\Delta}$.
It is therefore natural to ask how much this bound can be improved
if $G$ contains no $K_{\Delta,\Delta}$-component.

Several upper bounds on $i(G)$ in terms of the order and the vertex degrees of $G$ are known.
Cho et al.~\cite{CKKO23} proved that if $\Delta\ge1$,
$\Delta(G)\le\Delta$, and $G$ has no isolated vertices, then
\begin{align}
i(G)\le\left(1-\frac{\Delta}{\lfloor(\Delta+2)^2/4\rfloor}\right)n. \notag
\end{align}
For graphs with positive minimum degree, Goddard and
Henning~\cite{GH26} proved $i(G)\le n/2$ when
$\Delta(G)\le\delta(G)+2$. They obtained the same bound when
$\Delta(G)\le\delta(G)+3$ and the vertices of degree $\delta(G)+3$
induce a bipartite graph.

Rosenfeld~\cite{Ro64} proved that $i(G)\le n/2$ for every regular graph $G$ of positive degree.
For connected cubic graphs, Lam, Shiu and Sun~\cite{LSS99} obtained the following sharp bound.

\begin{theo}{\rm(Lam, Shiu and Sun~\cite{LSS99})}\label{theo1.1}
If $G$ is a connected cubic graph of order $n$ other than $K_{3,3}$,
then $i(G)\le2n/5$.
\end{theo}

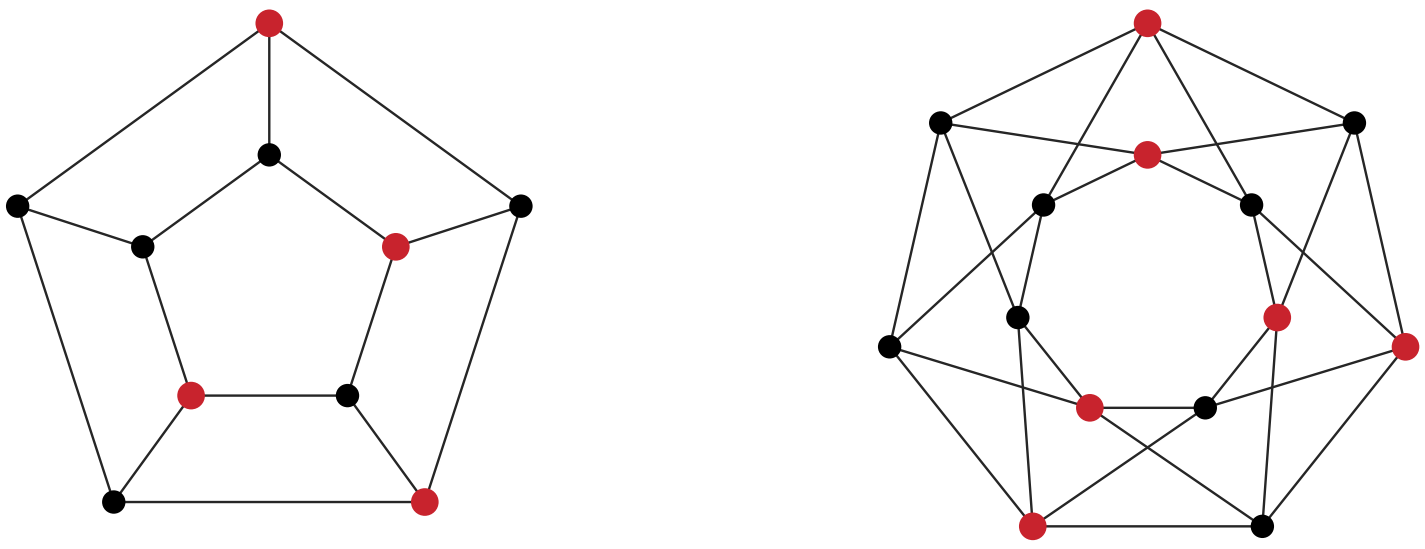
\begin{figure}[!htbp]
\vspace{15pt}
\centering
\begin{minipage}[t]{.37\textwidth}
\centering
\begin{tikzpicture}[
  graph edge/.style={draw=black!85,line width=.45pt}]
  \path[use as bounding box] (-2.1,-1.85) rectangle (2.1,1.95);
  \foreach \i in {0,...,4}{
    \pgfmathsetmacro{\ang}{90-72*\i}
    \coordinate (x\i) at (\ang:1.75);
    \coordinate (y\i) at (\ang:.88);
  }
  \foreach \i in {0,...,4}{
    \pgfmathtruncatemacro{\j}{mod(\i+1,5)}
    \draw[graph edge] (x\i)--(x\j);
    \draw[graph edge] (y\i)--(y\j);
    \draw[graph edge] (x\i)--(y\i);
  }
  \foreach \i in {0,...,4}{
    \fill (x\i) circle[radius=2.2pt];
    \fill (y\i) circle[radius=2.2pt];
  }
  \foreach \i in {0,2}{\fill[Dred] (x\i) circle[radius=2.6pt];}
  \foreach \i in {1,3}{\fill[Dred] (y\i) circle[radius=2.6pt];}
\end{tikzpicture}

\medskip
\small (a) $P=C_5\square K_2$
\end{minipage}%
\begin{minipage}[t]{.37\textwidth}
\centering
\begin{tikzpicture}[
  graph edge/.style={draw=black!85,line width=.45pt}]
  \path[use as bounding box] (-2.1,-1.85) rectangle (2.1,1.95);
  \foreach \i in {0,...,6}{
    \pgfmathsetmacro{\ang}{90-360*\i/7}
    \coordinate (a\i) at (\ang:1.75);
    \coordinate (b\i) at (\ang:.88);
  }
  \foreach \i in {0,...,6}{
    \pgfmathtruncatemacro{\j}{mod(\i+1,7)}
    \foreach \u in {a,b}{\foreach \v in {a,b}{
      \draw[graph edge] (\u\i)--(\v\j);
    }}
  }
  \foreach \i in {0,...,6}{
    \fill (a\i) circle[radius=2.2pt];
    \fill (b\i) circle[radius=2.2pt];
  }
  \foreach \i in {0,2,4}{
    \fill[Dred] (a\i) circle[radius=2.6pt];
    \fill[Dred] (b\i) circle[radius=2.6pt];
  }
\end{tikzpicture}

\medskip
\small (b) $H_4=C_7[\overline{K_2}]$
\end{minipage}
\caption{The graphs $P$ and $H_4$. The red vertices form a minimum
independent dominating set in each graph.}
\label{fig1}
\vspace{10pt}
\end{figure}

Let $P=C_5\square K_2$ be the \emph{pentagonal prism}, consisting of two disjoint
$5$-cycles with corresponding vertices joined by edges (see Figure~\ref{fig1}(a)).
Since $P$ has order $10$ and $i(P)=4$~\cite{CCP23,LSS99}, the bound in
Theorem~\ref{theo1.1} is sharp.
Dorbec et al.~\cite{DHMS15} proved that $i(G)\le 3n/8$
if $G$ is a connected cubic graph other than $P$ and contains no copy of $K_{2,3}$.
For cubic graphs without $4$-cycles, Cho et al.~\cite{CCKP23}
obtained the sharp bound $i(G)\le 5n/14$.

Cho, Choi and Park~\cite{CCP23} extended Theorem~\ref{theo1.1}
to connected regular graphs of degree at least four.

\begin{theo}{\rm(Cho, Choi and Park~\cite{CCP23})}\label{theo1.2}
Let $\Delta\ge4$ be an integer. If $G$ is a connected $\Delta$-regular graph
of order $n$ other than $K_{\Delta,\Delta}$, then
\begin{align}
i(G)\le\frac{\Delta-1}{2\Delta-1}n. \notag
\end{align}
\end{theo}

Let $\overline{K_2}$ be the edgeless graph of order two. For $t\ge3$, let
$C_t[\overline{K_2}]$ be the graph obtained from $C_t$ by replacing each vertex
with a pair of nonadjacent vertices and joining consecutive pairs by all four
possible edges. The $4$-regular graph $H_4=C_7[\overline{K_2}]$ in
Figure~\ref{fig1}(b) has order $14$ and satisfies $i(H_4)=6$~\cite{CCP23}.
Thus the bound in Theorem~\ref{theo1.2} is sharp for $\Delta=4$.
However, Cho, Choi and Park~\cite{CCP23} noted that it was unknown whether the bound
was tight for $\Delta\ge5$, as they had been unable to construct examples
attaining equality.

Let $\Delta\ge3$ be an integer, and let $G$ be a $\Delta$-regular graph of
order $n$ and size $m$ with no component isomorphic to $K_{\Delta,\Delta}$.
Since $(\Delta-1)/(2\Delta-1)=2/5$ when $\Delta=3$, it follows from
Theorem~\ref{theo1.1} for $\Delta=3$ and Theorem~\ref{theo1.2}
for $\Delta\ge4$ that each component $H$ of $G$ satisfies
$i(H)\le (\Delta-1)|V(H)|/(2\Delta-1)$.
Summing over all components of $G$ and using $2m=\Delta n$, we obtain
\begin{align}
i(G)\le \frac{\Delta-1}{2\Delta-1}n
 =n-\frac{\Delta n}{2\Delta-1}
 =n-\frac{m}{\Delta-\frac12}. \notag
\end{align}
Very recently, Rautenbach and Schwartze~\cite{RS26} conjectured that
the assumption of regularity can be dropped.

\begin{conj}{\rm(Rautenbach and Schwartze~\cite{RS26})}\label{conj1.3}
Let $\Delta\ge3$ be an integer, and let $G$ be a graph of order $n$ and
size $m$, with $\Delta(G)\le \Delta$ and no $K_{\Delta,\Delta}$-component. Then
\begin{align}
i(G)\le n-\frac{m}{\Delta-\frac12}. \notag
\end{align}
\end{conj}

In support of Conjecture~\ref{conj1.3}, Rautenbach and Schwartze~\cite{RS26}
proved the following two results by using exchange arguments and linear programming.

\begin{theo}{\rm(Rautenbach and Schwartze~\cite{RS26})}\label{theo1.4}
Let $\Delta\ge3$ be an integer, and let $G$ be a graph of order $n$ and
size $m$, with $\Delta(G)\le \Delta$ and no $K_{\Delta,\Delta}$-component. Then
\begin{align}
i(G)\le n-\frac{m}{\Delta-\frac12+\frac1{2\Delta}}. \notag
\end{align}
\end{theo}

\begin{theo}{\rm(Rautenbach and Schwartze~\cite{RS26})}\label{theo1.5}
If $G$ is a subcubic graph of order $n$ and size $m$ with no
$K_{3,3}$-component, then $i(G)\le n-11m/29$.
\end{theo}

For $\Delta=3$, the coefficient $11/29$ in Theorem~\ref{theo1.5}
lies strictly between $3/8$ in Theorem~\ref{theo1.4} and $2/5$ in
Conjecture~\ref{conj1.3}. A related estimate of Dantas et al.~\cite{DHBR26}
states that, for $\Delta\ge3$, a connected graph with
$\Delta(G)\le\Delta$ and $n>2\Delta$ satisfies
\begin{align}
i(G)\le \bigl(1-\Omega(\Delta^{-4})\bigr)n-\frac m\Delta
            +O(\Delta^{-2}). \notag
\end{align}
Here the asymptotic notation means that there are absolute constants $c,C>0$ such that,
for all sufficiently large $\Delta$, the $\Omega$-term is at least
$c\Delta^{-4}$ and the $O$-term has absolute value at most $C\Delta^{-2}$.

In this paper, we prove Conjecture~\ref{conj1.3} and characterize all graphs attaining equality.
Here $H_3$ denotes the nonregular graph of order $14$
defined in Section~2 and shown in Figure~\ref{fig4}.

\begin{theo}\label{theo1.6}
Let $\Delta\ge3$ be an integer, and let $G$ be a graph of order $n$ and size $m$
with maximum degree at most $\Delta$ and no component isomorphic to $K_{\Delta,\Delta}$.
Then
\begin{align}\label{eqn1}
i(G)\le n-\frac{m}{\Delta-\frac12}
             =n-\frac{2m}{2\Delta-1}.
\end{align}
The bound in~\eqref{eqn1} is attained if and only if one of the following holds:
\begin{itemize}
\item[{\rm (i)}] $\Delta=3$ and every nontrivial component of $G$ is isomorphic to
$P$ or to $H_3$;
\item[{\rm (ii)}] $\Delta=4$ and every nontrivial component of $G$ is isomorphic to
$H_4$;
\item[{\rm (iii)}] $\Delta\ge5$ and $G$ is edgeless.
\end{itemize}
\end{theo}

Theorem~\ref{theo1.6} follows from Theorems~\ref{theo2.3}, \ref{theo3.1} and~\ref{theo4.1}.
The graphs $P$ and $H_4$ in Figure~\ref{fig1} show that the bound
in~\eqref{eqn1} is sharp for $\Delta=3$ and $\Delta=4$, respectively.
For $\Delta\ge5$, we prove the stronger bound
\begin{align}
i(G)\le n-\frac{m}{\Delta-\frac59}. \notag
\end{align}
Since $5/9>1/2$, this gives strict inequality in~\eqref{eqn1} whenever $m>0$.
For $\Delta$-regular graphs, substituting $2m=\Delta n$ yields the following bound
(see Corollary~\ref{coro4.4})
\begin{align}\label{eqn2}
\sup_H\frac{i(H)}{|V(H)|}\le\frac{9\Delta-10}{18\Delta-10}
      <\frac{\Delta-1}{2\Delta-1}-\frac{1}{36\Delta},
\end{align}
where $H$ ranges over all connected $\Delta$-regular graphs other than
$K_{\Delta,\Delta}$.
For each fixed $\Delta\ge5$,~\eqref{eqn2} shows that $i(H)/|V(H)|$
is bounded away from $(\Delta-1)/(2\Delta-1)$, so the bound of
Cho, Choi and Park~\cite{CCP23} in Theorem~\ref{theo1.2} is not sharp.
On the other hand, Blumenthal~\cite{Bl26} proved that the supremum in~\eqref{eqn2}
tends to $1/2$ as $\Delta\to\infty$.

The remainder of this paper is organized as follows.
In Section~2, we apply a result of Bre\v{s}ar, Dravec and Henning~\cite{BDH25}
to prove Theorem~\ref{theo2.3} for $\Delta=3$.
In Section~3, we establish several lemmas on independent dominating sets for $\Delta\ge4$
and use them to prove Theorem~\ref{theo3.1} for $\Delta=4$.
In Section~4, we complete the proof of Theorem~\ref{theo1.6} by establishing
a stronger bound for $\Delta\ge5$ (see Theorem~\ref{theo4.1}).

\section{The case \ensuremath{\Delta=3}}

In this section, we prove the bound in~\eqref{eqn1} for $\Delta=3$
and characterize the subcubic graphs attaining equality.

We first recall some definitions and a result of Bre\v{s}ar, Dravec and Henning~\cite{BDH25}.
For a subcubic graph $H$, the \emph{vertex weight} of $H$ is defined as
\begin{align}\label{eqn3}
w(H)=8n_0(H)+5n_1(H)+4n_2(H)+3n_3(H).
\end{align}
A vertex of degree $d\in\{1,2,3\}$ contributes $6-d$ to $w(H)$, and
an isolated vertex contributes $8$.

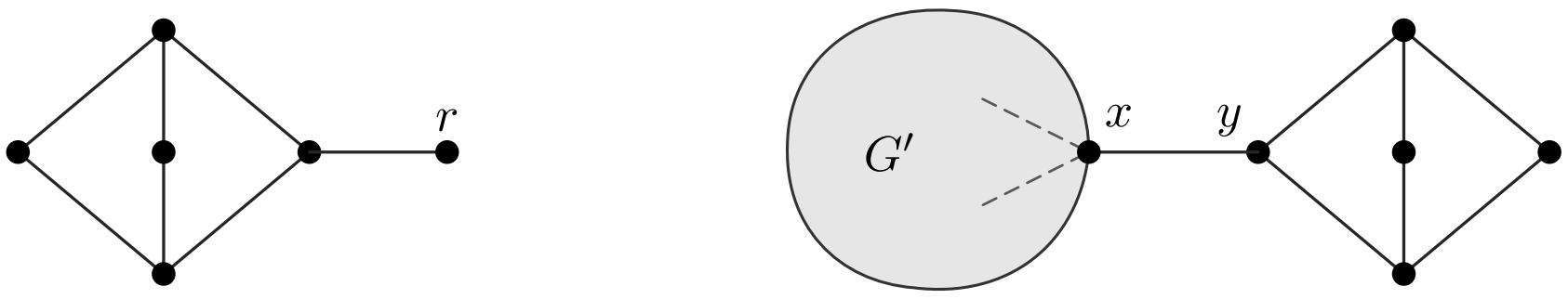
\begin{figure}[H]
\centering
\begin{tikzpicture}[x=1.4cm,y=1.4cm,line cap=round,line join=round,
  block edge/.style={draw=black!85,line width=.62pt},
  vertex tag/.style={font=\small,inner sep=4.1pt}]
  \foreach \p/\shift in {A/0,B/6.3}{
    \begin{scope}[shift={(\shift,0)}]
      \coordinate (\p n) at (0,.62);
      \coordinate (\p s) at (0,-.62);
      \coordinate (\p l) at (-.74,0);
      \coordinate (\p c) at (0,0);
      \coordinate (\p r) at (.74,0);
      \foreach \k in {l,c,r}{\draw[block edge] (\p n)--(\p\k)--(\p s);}
      \foreach \k in {n,s,l,c,r}{\fill (\p\k) circle[radius=2.4pt];}
    \end{scope}
  }
  \coordinate (root) at (1.44,0);
  \draw[block edge] (Ar)--(root);
  \fill (root) circle[radius=2.4pt];
  \node[vertex tag,above] at (root) {$r$};
  \node[font=\small,inner ysep=0pt] at (.35,-1.20) {(a) The base graph $B_1$};
  \begin{scope}[shift={(4,0)}]
    \coordinate (attach) at (.70,0);
    \path[draw=black!80,fill=black!10,line width=.58pt]
      (attach) .. controls (.70,.38) and (.44,.70) .. (.00,.72)
      .. controls (-.45,.75) and (-.81,.49) .. (-.83,.07)
      .. controls (-.86,-.38) and (-.57,-.66) .. (-.19,-.69)
      .. controls (.29,-.75) and (.65,-.47) .. (attach) -- cycle;
    \draw[draw=black!65,line width=.52pt,densely dashed]
      (.16,.27)--(attach)--(.16,-.27);
    \node[vertex tag] at (-.31,0) {$G'$};
    \draw[block edge] (attach)--(Bl);
    \fill (attach) circle[radius=2.4pt];
    \node[vertex tag,above right,inner sep=3pt,text depth=2pt] at (attach) {$x$};
    \node[vertex tag,above left,inner sep=3pt,text depth=2pt] at (Bl) {$y$};
    \node[font=\small,inner ysep=0pt] at (1.10,-1.20) {(b) An extension of $G'$};
  \end{scope}
\end{tikzpicture}
\setlength{\abovecaptionskip}{5pt}
\caption{The base graph $B_1$ and one extension in $\mathcal B$.
In (b) the shaded region represents $G'$, and the dashed segments indicate
up to two edges incident with $x$ in $G'$. The new edge $xy$ joins $x$
to a degree-two vertex of the added $K_{2,3}$.}
\label{fig2}
\end{figure}

The family $\mathcal B$ of \emph{bad graphs} is defined recursively as follows.
Let $B_1$ be the graph obtained from $K_{2,3}$ by adding a new vertex $r$
and joining it to a vertex in the part of size three (see Figure~\ref{fig2}(a)).
We call $B_1$ the \emph{base graph} and the leaf $r$ its \emph{root}.
The family $\mathcal B$ consists of $B_1$ and all graphs obtained from $B_1$
by repeatedly applying the following operation.
In the current graph $G'$, choose a vertex $x$ of degree at most two.
In a vertex-disjoint copy of $K_{2,3}$, choose a vertex $y$ of degree
two and add the edge $xy$. This is the only edge added between the
two graphs, and no vertices are identified. Both $x$ and $y$ now
have degree at most three, so the resulting graph is still subcubic.
The root remains $r$. In particular, one may choose $x=r$ whenever
the current degree of $r$ is at most two.
Figure~\ref{fig2}(b) illustrates the operation for a graph $G'\in\mathcal B$. Taking $G'=B_1$ and
$x=r$ gives a graph whose root has degree two.

Note that the root of a bad graph is uniquely determined.
Indeed, the edge attaching
each new copy is its only edge to the earlier graph, so no cycle is
created between the two. Inductively, every cycle lies entirely in one
copy of $K_{2,3}$. All five vertices of each copy lie on cycles, leaving
$r$ as the unique vertex on no cycle. Let $\mathcal B_1$ consist of the
bad graphs whose root has degree one. Thus $B_1$ is a single graph,
whereas $\mathcal B_1$ contains $B_1$ and all its extensions in which
the attachment vertex $x$ is never $r$.

We next recall the two types of \emph{troublesome configurations} introduced in~\cite{BDH25}.
Let $B\in\mathcal B_1$, let $v_1$ be its root and let $w_1$ be the unique neighbor of $v_1$ in $B$. Choose any
vertex $w_2$ of degree two in $B$. The vertices $w_1$ and $w_2$
need not lie in the same copy of $K_{2,3}$. Add a new
vertex $v_2$ and the two edges $v_1v_2$ and $v_2w_2$, and denote the
resulting graph by $T$. In $T$, the neighbors of $v_1$ are $w_1$ and $v_2$,
and those of $v_2$ are $v_1$ and $w_2$. Thus both $v_1$ and $v_2$ have degree two.

\vspace{15pt}
\begin{figure}[H]
\centering
\begin{tikzpicture}[x=1.4cm,y=1.4cm,line cap=round,line join=round,
    inside/.style={draw=black!85,line width=.62pt},
    exit/.style={draw=black,line width=.8pt},
    tag/.style={font=\small,inner sep=5.5pt}]
  \foreach \panel/\offset/\part in {1/0/a,2/6.65/b}{
    \begin{scope}[xshift=\offset cm]
    \coordinate (a) at (-.74,0);      \coordinate (w) at (.74,0);
    \coordinate (x) at (0,.62);       \coordinate (y) at (0,-.62);
    \coordinate (c) at (0,0);
    \coordinate (vone) at (-.74,1);
    \coordinate (vtwo) at (.74,1);
    \coordinate (outone) at (-1.20,1.56);
    \coordinate (outtwo) at (1.20,1.56);
    \foreach \t in {a,c,w}{\draw[inside] (x)--(\t)--(y);}
    \draw[inside] (a)--(vone)--(vtwo)--(w);
    \ifnum\panel=2\relax
      \draw[exit] (vone)--(outone);
      \draw[exit,fill=white] (outone) circle[radius=2pt];
    \fi
    \draw[exit] (vtwo)--(outtwo);
    \draw[exit,fill=white] (outtwo) circle[radius=2pt];
    \foreach \t in {a,w,x,y,c,vone,vtwo}{\fill (\t) circle[radius=2.4pt];}
    \node[tag,left,yshift=-3pt] at (vone) {$v_1$};
    \node[tag,right,yshift=-3pt] at (vtwo) {$v_2$};
    \node[tag,left] at (a) {$w_1$};
    \node[tag,right] at (w) {$w_2$};
    \node[font=\small,inner ysep=0pt] at (0,-1.20) {(\part) Type \panel};
    \end{scope}
  }
\end{tikzpicture}
\setlength{\abovecaptionskip}{5pt}
\caption{The two types of troublesome configuration, both built from
$B_1$. The filled vertices induce $T$, and the open circles represent vertices outside $T$.
In (a), only $v_2$ has an edge leaving $T$. In (b), $v_1$ and $v_2$
each have one, and the outside endpoints may coincide.}
\label{fig3}
\end{figure}
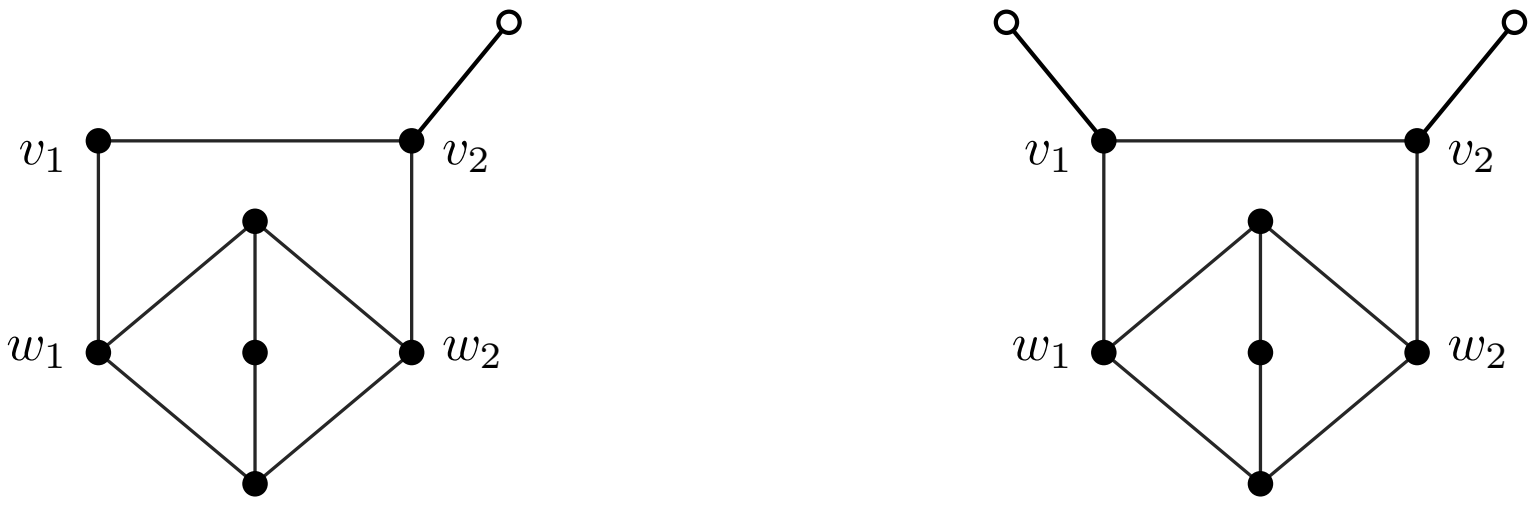

Let $H$ be a subcubic graph. An induced copy of $T$ in $H$ is a
\emph{troublesome configuration}
if it meets the rest of $H$ in one of the following two ways. An edge
\emph{leaves} $T$ if it has exactly one endpoint in $V(T)$.
\begin{itemize}
\item[{\rm (i)}] \emph{Type 1:} Exactly one edge leaves $T$, at $v_2$.
Then $d_H(v_1)=2$ and $d_H(v_2)=3$.
\item[{\rm (ii)}] \emph{Type 2:} Exactly two edges leave $T$, one at $v_1$ and
one at $v_2$. Then $d_H(v_1)=d_H(v_2)=3$. The two edges may have the
same endpoint outside $T$.
\end{itemize}
Every vertex of $T$ other than $v_1$ and $v_2$ has the same neighbors in $H$ as in $T$.
Figure~\ref{fig3} illustrates both types for the same graph $T$.

Write $b(H)$ for the number of components of $H$ that belong to
$\mathcal B$. A bad graph contained in a larger component
does not count. Let $\operatorname{tc}(H)$ be the maximum size of
a collection of pairwise vertex-disjoint troublesome configurations in
$H$, allowing both types. This convention suffices for the next bound,
since any collection of disjoint configurations counted in~\cite{BDH25}
has size at most $\operatorname{tc}(H)$.

\begin{theo}{\rm(Bre\v{s}ar, Dravec and Henning~\cite{BDH25})}\label{theo2.1}
If $H$ is a subcubic graph with neither a
$K_{3,3}$-component nor a $P$-component, then
\begin{align}
8i(H)\le w(H)+2\operatorname{tc}(H)+2b(H). \notag
\end{align}
For every $H\in\mathcal B$, one also has $8i(H)=w(H)+2$.
\end{theo}

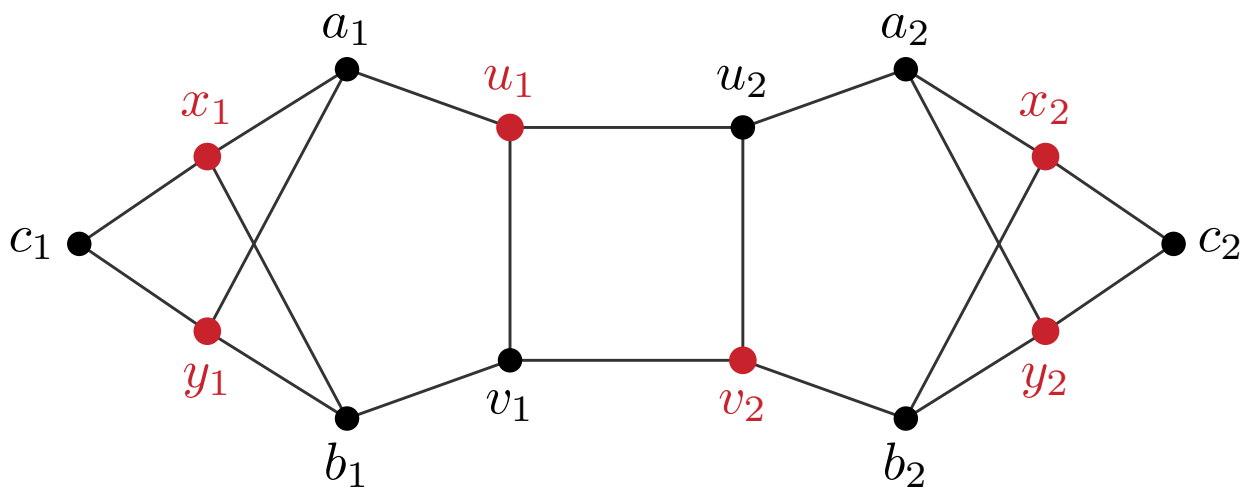
\begin{figure}[htbp]
\centering
\begin{tikzpicture}[x=.77cm,y=.77cm,
  graph edge/.style={draw=black!80,line width=.55pt},
  point label/.style={font=\small,inner sep=#1pt}]
  \coordinate (x1) at (-3.6,.75);
  \coordinate (y1) at (-3.6,-.75);
  \coordinate (a1) at (-2.4,1.5);
  \coordinate (b1) at (-2.4,-1.5);
  \coordinate (c1) at (-4.7,0);
  \coordinate (u1) at (-1,1);
  \coordinate (v1) at (-1,-1);
  \coordinate (x2) at (3.6,.75);
  \coordinate (y2) at (3.6,-.75);
  \coordinate (a2) at (2.4,1.5);
  \coordinate (b2) at (2.4,-1.5);
  \coordinate (c2) at (4.7,0);
  \coordinate (u2) at (1,1);
  \coordinate (v2) at (1,-1);
  \foreach \j in {1,2}{
    \foreach \s in {x,y}{\foreach \t in {a,b,c}{
      \draw[graph edge] (\s\j)--(\t\j);
    }}
    \draw[graph edge] (a\j)--(u\j)--(v\j)--(b\j);
  }
  \draw[graph edge] (u1)--(u2);
  \draw[graph edge] (v1)--(v2);
  \foreach \s/\j/\pos/\gap in {x/1/above/6,y/1/below/6,x/2/above/6,y/2/below/6,
                               u/1/above/5.5,v/2/below/5.5}{
    \fill[Dred] (\s\j) circle[radius=2.6pt];
    \node[point label=\gap,\pos,text=Dred] at (\s\j) {$\s_\j$};
  }
  \foreach \s/\j/\pos/\gap in {a/1/above/4.3,b/1/below/4.3,c/1/left/4.3,v/1/below/5.5,
                               a/2/above/4.3,b/2/below/4.3,c/2/right/4.3,u/2/above/5.5}{
    \fill (\s\j) circle[radius=2.3pt];
    \node[point label=\gap,\pos] at (\s\j) {$\s_\j$};
  }
\end{tikzpicture}
\caption{The nonregular graph $H_3$.
The red vertices form a minimum independent
dominating set as in the proof of Theorem~\ref{theo2.3}.}
\label{fig4}
\end{figure}

The graph $H_3$ in Theorem~\ref{theo1.6} appears in~\cite{BDH25} as an
example attaining equality in Theorem~\ref{theo2.1}.
We recall its construction (see Figure~\ref{fig4}).
Take a copy of $K_{2,3}$ with parts $\{x,y\}$ and $\{a,b,c\}$.
Add a path $a u v b$ whose two internal vertices $u,v$ are new.
Denote this seven-vertex graph by $T^\ast$ and call $u,v$ its \emph{ports}.
In each of Figures~\ref{fig3}(a) and~\ref{fig3}(b), the filled vertices
induce a copy of $T^\ast$, with the path $w_1v_1v_2w_2$ corresponding
to the path $a u v b$. For $j=1,2$, take a copy $T_j$ of $T^\ast$, using the
subscript $j$ for each of its vertices. Form $H_3$ from the two
disjoint copies by adding the edges $u_1u_2$ and $v_1v_2$, so that
each copy is a configuration of type~2. Since each copy of $T^\ast$ has nine
edges, $H_3$ has $14$ vertices and $2\cdot9+2=20$ edges.
The vertices $c_1$ and $c_2$ have degree two, and all other vertices have degree three.

\vspace{15pt}
\vspace{10pt}

The following elementary result will be used in the proofs of Theorems~\ref{theo2.3} and~\ref{theo3.1}.

\begin{lem}\label{lem2.2}
For every $h\ge3$, we have $i(C_h)=\lceil h/3\rceil$.
\end{lem}

\pf Write $C_h=v_1v_2\cdots v_hv_1$ and put $s=\lceil h/3\rceil$.
Since each vertex dominates only itself and its two neighbors, every
dominating set has at least $s$ vertices.

For the upper bound, put $q=\lfloor h/3\rfloor$ and select
$v_{3j-1}$ for $1\le j\le q$. These vertices form an independent set
since their indices differ by multiples of three and neither endpoint
of the edge $v_hv_1$ is selected. For $1\le j\le q$, the selected vertex
$v_{3j-1}$ dominates the triple $v_{3j-2},v_{3j-1},v_{3j}$.
If $h>3q$, also select $v_h$. It dominates the one or two remaining
vertices. Neither $v_1$ nor $v_{h-1}$ was selected, since
$h-1\in\{3q,3q+1\}$. The resulting independent dominating set has
size $q$ if $h=3q$ and $q+1$ otherwise. In either case, its size is $s$. \qed

\bigskip

We now use Theorem~\ref{theo2.1} to prove the main result of this section.
We remark that we also have a direct proof that does not rely on
Theorem~\ref{theo2.1}, but it is considerably longer.

\begin{theo}\label{theo2.3}
Let $G$ be a graph of order $n$ and size $m$ with $\Delta(G)\le3$
and no $K_{3,3}$-component. Then
\begin{align}
i(G)\le n-\frac{2m}{5}, \notag
\end{align}
with equality if and only if every nontrivial component of $G$ is isomorphic
to $P$ or to $H_3$.
\end{theo}

\pf Since $n$, $m$ and $i(G)$ are additive over the components of $G$,
it suffices to prove the bound and characterize equality when $G$ is connected.
For $G=K_1$, both sides are $1$.
For $G=P$, we have
$i(P)=4=10-2\cdot15/5$ (see Figure~\ref{fig1}(a)).
We may therefore assume that $G$ has an edge and is not isomorphic to $P$.
Since $G$ is connected and $G\not\cong K_{3,3}$ by hypothesis,
Theorem~\ref{theo2.1} applies.

As $G$ is connected and has an edge, $n_0(G)=0$. Thus, by~\eqref{eqn3}
and the degree-sum formula,
$w(G)=\sum_{v\in V(G)}(6-d_G(v))=6n-2m$. Hence
\begin{align}\label{eqn4}
8\left(n-\frac{2m}{5}\right)-w(G)
 =\frac{10n-6m}{5}
 =\frac15\sum_{v\in V(G)}(10-3d_G(v)).
\end{align}
A vertex of degree $1$, $2$ or $3$ contributes $7$, $4$ or $1$,
respectively, to the sum in~\eqref{eqn4}. If $G=B_1$, the sum is
$7+2\cdot4+3=18$. Every other bad graph has at least $6+5=11$
vertices, since each extension adds five vertices. Thus the sum exceeds
$10$ for every bad graph, and $8i(G)=w(G)+2$ gives strict inequality.

Suppose now that $G$ is not bad. Then $b(G)=0$ by connectedness.
Let $T_1,\ldots,T_t$ be a largest collection of pairwise vertex-disjoint
troublesome configurations, where $t=\operatorname{tc}(G)$ may be zero.
We claim that each $T_j$ contributes at least $10$ to the sum
in~\eqref{eqn4}. If its underlying bad graph is not $B_1$, then $T_j$
has at least $11+1=12$ vertices, each contributing at least one.
Otherwise $T_j$ is a copy of $T^\ast$,
since the two vertices of degree two in $B_1$ are interchangeable.
Use the notation of $T^\ast$ with subscript $j$, labeling the ports so that
$v_j$ has a neighbor outside $T_j$. In $G$, the vertices
$x_j,y_j,a_j,b_j,v_j$ have degree three, and $c_j$ has degree two.
The remaining port $u_j$ has degree two in type~1 and three in type~2.
Hence the contribution is $5+4+4=13$ in type~1 and $5+4+1=10$ in type~2.

Each uncovered vertex contributes at least one. By Theorem~\ref{theo2.1}
and~\eqref{eqn4},
\begin{align}
8i(G)\le w(G)+2t\le w(G)+\frac15\sum_{v\in V(G)}(10-3d_G(v))
 =8\left(n-\frac{2m}{5}\right). \notag
\end{align}
Equality forces the $T_j$ to cover $V(G)$, so $t\ge1$.
Each $T_j$ must contribute exactly $10$ and hence must be a copy of
$T^\ast$ of type~2. Since only ports have outside
neighbors and each port has exactly one, the edges between the copies form a perfect matching on
$U=\bigcup_{j=1}^t\{u_j,v_j\}$. Together with the edges $u_jv_j$,
they form the $2$-regular graph $G[U]$. The two ports of each copy
lie in the same component of $G[U]$, and every edge between copies
lies in $G[U]$. Thus the connectedness of $G$ implies that $G[U]$
is connected. It is therefore a cycle of length $2t$, called the
\emph{port cycle}, and $t\ge2$ since $G$ is simple.

There are $7t$ vertices and $9t+t=10t$ edges, since the matching on
$U$ has $t$ edges. Thus equality means $i(G)=3t$. Choose $x_j,y_j$
in every $T_j$ and a minimum independent dominating set of $G[U]$.
The only neighbors of $x_j,y_j$ are $a_j,b_j,c_j$, so the union is
independent and dominates $G$. Lemma~\ref{lem2.2} gives
\begin{align}
3t=i(G)\le 2t+\lceil 2t/3\rceil=3t-\lfloor t/3\rfloor. \notag
\end{align}
Here we used $\lceil t-t/3\rceil=t-\lfloor t/3\rfloor$ for integral $t$.
Thus $t<3$, and hence $t=2$. The two possible matchings between
the ports of $T_1$ and $T_2$ give isomorphic graphs. Indeed, the
automorphism of $T_2$ that interchanges $a_2$ with $b_2$ and $u_2$ with
$v_2$ takes one matching to the other when extended by the identity
on $T_1$. Hence $G\cong H_3$.

Conversely, Figure~\ref{fig4} shows the independent dominating set
$\{x_1,y_1,x_2,y_2,u_1,v_2\}$ of $H_3$ obtained by choosing opposite
vertices $u_1,v_2$ of the port cycle $u_1u_2v_2v_1u_1$.
To see that six vertices are necessary, let $D$ be any independent
dominating set of $H_3$. For $j=1,2$, we have
$N(x_j)=N(y_j)=\{a_j,b_j,c_j\}$. If $D$ contained exactly one of
$x_j,y_j$, then by independence it would contain none of their common
neighbors, leaving the other vertex undominated.
Thus $D$ contains both $x_j$ and $y_j$ or neither.
If $D$ contains neither, then to dominate
$c_j,a_j,b_j$ it must contain $c_j$ and meet both $\{a_j,u_j\}$
and $\{b_j,v_j\}$. These three requirements use distinct vertices
of $T_j$. If $D\cap V(T_j)=\{x_j,y_j\}$, then neither port is dominated
within $T_j$, so both must be dominated from the other copy.
This would put both ports
of that copy in $D$, contrary to their adjacency. Thus each copy
contributes at least three vertices, proving
$i(H_3)=6=14-2\cdot20/5$. Additivity now gives both directions
for arbitrary $G$. \qed

\bigskip

Since neither $K_1$ nor $H_3$ is cubic, it follows from
Theorem~\ref{theo2.3} that a cubic graph $G$ with no
$K_{3,3}$-component satisfies $i(G)=2n/5$ if and only if
every component of $G$ is isomorphic to $P$.
In fact, Bre\v{s}ar, Dravec and Henning~\cite{BDH25}
proved that every connected cubic graph $G$ other than
$K_{3,3}$ and $P$ satisfies $i(G)\le3n/8$.

\section{The case \ensuremath{\Delta=4}}

In this section, we establish several lemmas for graphs of maximum degree at most $\Delta$,
where $\Delta\ge4$. We then apply these lemmas to prove the following result for $\Delta=4$.

\begin{theo}\label{theo3.1}
Let $G$ be a graph of order $n$ and size $m$ with $\Delta(G)\le4$
and no $K_{4,4}$-component. Then
\begin{align}
i(G)\le n-\frac{2m}{7}, \notag
\end{align}
with equality if and only if every nontrivial component of $G$ is
isomorphic to $H_4$.
\end{theo}

Let $I$ be a minimum independent dominating set of $G$.
Since $|I|=i(G)$, the desired bound is equivalent to $2m\le7|V(G)\setminus I|$.
We shall prove this inequality by a discharging argument.
For this purpose, we first consider exchanges that yield another minimum independent dominating set.

\subsection{Exchange lemmas for \ensuremath{\Delta\ge4}}

Let $\Delta\ge4$ be an integer, and let $G$ be a graph of order $n$
and size $m$ with $\Delta(G)\le\Delta$ and no $K_{\Delta,\Delta}$-component.
We first introduce some notation which will be used throughout this section and the next.
Let $I$ be a minimum independent dominating set of $G$ and let $J=V(G)\setminus I$.
Since $I$ dominates $J$, we have $1\le d_I(x)\le\Delta$ for each $x\in J$. Thus the sets
\begin{align}
J_r=\{x\in J:d_I(x)=r\}\quad(1\le r\le\Delta) \notag
\end{align}
partition $J$. We call $J_r$ the $r$-th \emph{layer}. The first and last
layers are $J_1$ and $J_\Delta$, respectively. Let
$J_{\rm mid}=\bigcup_{r=2}^{\Delta-2}J_r$ be the union of the
\emph{middle layers}. Note that $N(v)=N_I(v)$ for each $v\in J_\Delta$, since all its $\Delta$ neighbors lie in $I$.
An \emph{exchange} or \emph{switch} replaces $S\subseteq I$ by
$D\subseteq J$, giving $(I\setminus S)\cup D$.

For $S\subseteq I$, let
$F_I(S)=\{z\in J:N_I(z)\subseteq S\}$. These are precisely the vertices
of $J$ left undominated by $I\setminus S$.
For $v\in J_\Delta$ and $x\in J$, define
\begin{align}
X(v)=F_I(N_I(v))\setminus\{v\},
 \qquad Y(x)=\{v\in J_\Delta:x\in X(v)\}. \notag
\end{align}
We call $x$ a \emph{witness} for $v$ and $v$ a \emph{target} of $x$
if $x\in X(v)$, that is, if $x\ne v$ and $N_I(x)\subseteq N_I(v)$. In particular, $x$ and $v$ are not adjacent, since $N(v)\subseteq I$.
We call two distinct vertices
of $J$ \emph{$I$-twins} if they have the same $I$-neighborhood. Their
open neighborhoods in $G$ need not coincide.
The layers, witnesses, targets and $I$-twins depend on the choice of $I$.
When necessary, we specify the chosen set by writing $J_r(I)$ and $Y_I(x)$.

Let $C$ be a set of vertices of $G$ with the same open neighborhood.
Then $C$ is independent, since adjacent vertices have distinct open neighborhoods.
Moreover, every independent dominating set $D$ of $G$ satisfies either
$C\subseteq D$ or $C\cap D=\emptyset$. We call this the \emph{all-or-none property}.
Indeed, if $x\in C\cap D$ and $y\in C\setminus D$, then the independence
of $D$ gives $N(y)\cap D=N(x)\cap D=\emptyset$, contradicting the fact
that $D$ dominates $y$.

Partition the vertices of degree $\Delta$ into classes so that $x$ and $y$
belong to the same class if and only if $N(x)=N(y)$.
If a class contained $\Delta$ or more vertices, then any $\Delta$ of them
and their $\Delta$ common neighbors would form a copy of $K_{\Delta,\Delta}$.
Since each of these $2\Delta$ vertices already has $\Delta$ neighbors
in this copy, it would be a component of $G$, a contradiction.

Let $\mathcal C$ be the family of classes of size $\Delta-1$.
For $C\in\mathcal C$, write $N(C)$ for the common neighborhood of its
vertices. Distinct classes in $\mathcal C$ have disjoint neighborhoods,
since a common neighbor would have degree at least $2(\Delta-1)>\Delta$.
We say that $C$ is \emph{counted} for $I$ if $C\subseteq I$ or
$N(C)\subseteq I$. Following the approach of Cho, Choi and
Park~\cite{CCP23} for regular graphs, we define
\begin{align}
\kappa(I)&=\bigl|\{C\in\mathcal C:C\subseteq I\text{ or }N(C)\subseteq I\}\bigr|\label{eqn5}\\
\intertext{and}
\rho(I)&=\sum_{x\in J_1}|Y(x)|.\label{eqn6}
\end{align}
Suppose that a switch from $I$ to an independent dominating set $I'$
causes a class $C$ to be counted for $I'$ but not for $I$. By~\eqref{eqn5},
either $C\subseteq I'\setminus I$ by the all-or-none property, or
$N(C)\subseteq I'$ and $N(C)$ meets $I'\setminus I$.
The parameter $\rho(I)$ counts pairs $(x,v)$ with $x\in J_1$ and
$v\in Y(x)$. If $N_I(x)=\{a\}$, then $Y(x)=N(a)\cap J_\Delta$.

We now choose an independent dominating set $I$ of $G$ lexicographically as follows:
\begin{itemize}
\item[(I1)] minimize $|I|$;
\item[(I2)] subject to (I1), minimize $\kappa(I)$;
\item[(I3)] subject to (I1)--(I2), maximize $|J_\Delta(I)|$;
\item[(I4)] subject to (I1)--(I3), maximize $\rho(I)$.
\end{itemize}
When $\Delta=4$, we omit (I3), so that in (I4) we maximize $\rho(I)$
subject only to (I1) and (I2). We call any set $I$ chosen in this way
an \emph{extremal set}. Such a set exists since every maximal independent
set of $G$ is an independent dominating set and $G$ is finite.

For the following observation and Lemma~\ref{lem3.2}, we need only (I1).
Let $D\subseteq J$ be independent. Then $(I\setminus N_I(D))\cup D$
is independent and dominates $N_I(D)$. A vertex of $J$ is still undominated precisely when
it has lost all its $I$-neighbors and is outside $N[D]$. Thus the
set of undominated vertices is
\begin{align}
W_D=F_I(N_I(D))\setminus N[D]. \notag
\end{align}
Let $M$ be a maximal independent set of $G[W_D]$, taking $M=\emptyset$
if $W_D=\emptyset$. By maximality, $M$ dominates $W_D$. By the definition
of $W_D$, no edge joins $M$ to $(I\setminus N_I(D))\cup D$. Hence
$(I\setminus N_I(D))\cup D\cup M$ is an independent dominating set.
Since the three parts are disjoint, (I1) gives
\begin{align}\label{eqn7}
|N_I(D)|\le |D|+|M|\le |D|+|W_D|.
\end{align}

We next apply~\eqref{eqn7} with $|D|=1$ and record a consequence
for switches that replace two vertices by two others.
Note that~\eqref{eqn8} also follows from an argument of Haviland~\cite{Ha08}.
Rautenbach and Schwartze~\cite{RS26} stated~\eqref{eqn8} in terms of an
auxiliary graph $H$ on $J$ in which two distinct vertices are adjacent
if and only if their $I$-neighborhoods are comparable by inclusion.
Indeed, for $x\in J_r$, we have
\begin{align}
F_I(N_I(x))=N_H[x]\cap(J_1\cup\cdots\cup J_r)
\quad\text{and}\quad Y(x)=N_H(x)\cap J_\Delta. \notag
\end{align}
The equality case in Lemma~\ref{lem3.2}(i) follows from their proof,
and part~(ii) follows from~\eqref{eqn8} and their degree count.
We include the proofs in our notation since we shall need the equality case.

\begin{lem}\label{lem3.2}
Let $I$ be a minimum independent dominating set of $G$. With the notation above, the following statements hold.
\begin{itemize}
\item[{\rm (i)}] For every $x\in J$,
\begin{align}\label{eqn8}
|F_I(N_I(x))|\ge d_I(x).
\end{align}
If equality holds, then $F_I(N_I(x))$ is independent, and replacing
$N_I(x)$ in $I$ by that set gives another minimum independent dominating
set. In particular, $|X(v)|\ge\Delta-1$ for every $v\in J_\Delta$.
\item[{\rm (ii)}] If $x\in J$, then $|Y(x)|\le\Delta-1$. If in addition
$2\le d_I(x)\le\Delta-1$, then $|Y(x)|\le\Delta-2$.
\item[{\rm (iii)}] Suppose that $S\subseteq I$ and $A=F_I(S)$ satisfy
$|S|=|A|=2$ and $N_I(a)=S$ for both $a\in A$.
Then $I'=(I\setminus S)\cup A$ is a minimum independent dominating set
and $\kappa(I')=\kappa(I)$.
\end{itemize}
\end{lem}

\pf Fix $x\in J$ and put $F=F_I(N_I(x))$. For~(i), apply~\eqref{eqn7}
with $D=\{x\}$. Then $x\in F$ and $W_D=F\setminus N[x]\subseteq
F\setminus\{x\}$. Hence
\begin{align}
d_I(x)=|N_I(D)|\le 1+|M|\le1+|W_D|\le |F|. \notag
\end{align}
If $|F|=d_I(x)$, all three inequalities are equalities, so $M=W_D$
and $F=\{x\}\cup M$. The independent dominating set constructed above is
then $(I\setminus N_I(x))\cup F$ and has size $|I|$. Taking
$x=v\in J_\Delta$ gives $F=\{v\}\cup X(v)$, as required.

For~(ii), every $a\in N_I(x)$ sees $x$ and all of $Y(x)$.
Since $x\notin Y(x)$ and $N_I(x)\ne\emptyset$, this gives
$1+|Y(x)|\le\Delta$. If $2\le d_I(x)<\Delta$, then by~(i) there
exists $z\in F\setminus\{x\}$. As $d_I(z)\le d_I(x)<\Delta$, we have
$z\notin Y(x)$. Taking $a\in N_I(z)\subseteq N_I(x)$ gives
$2+|Y(x)|\le d(a)\le\Delta$, as required.

For~(iii), part~(i) applied to either member of $A$ shows that $I'$
is a minimum independent dominating set. If a class $C\in\mathcal C$
met $S$ or $A$, the all-or-none
property for $I$ and $I'$ would put all of $C$ in $S$ or all of $C$ in $A$,
contrary to $|C|=\Delta-1>2$. Nor can $N(C)$ meet $S\cup A$,
since each switched vertex already has two neighbors in the opposite pair
and so cannot have $\Delta-1$ further neighbors in $C$.
Thus neither $C$ nor $N(C)$ changes its intersection with the chosen
set, proving $\kappa(I')=\kappa(I)$. \qed

\bigskip

We now consider a set of $\Delta-1$ vertices in $J_{\Delta-1}$ having the same $I$-neighborhood.

\begin{lem}\label{lem3.3}
Let $I$ be an independent dominating set of $G$ satisfying {\rm (I1)} and
{\rm (I2)}, and let $v\in J_\Delta$. Suppose that $A=\{a_1,\ldots,a_{\Delta-1}\}$
is a subset of $X(v)\cap J_{\Delta-1}$ and that
\begin{align}
N_I(a_1)=\cdots=N_I(a_{\Delta-1})=S. \notag
\end{align}
Then the vertices of $A$ have a common neighbor $u\in J_1$ such that
\begin{align}\label{eqn9}
|Y(u)|\le |X(v)\cap J_1|
\end{align}
and
\begin{align}\label{eqn10}
\bigcup_{x\in J_{\Delta-1}\cap N(u)}Y(x)=\{v\}.
\end{align}
\end{lem}

\pf Write $N_I(v)=S\cup\{w_0\}$, where $w_0\notin S$. Each $s\in S$
sees all $\Delta-1$ members of $A$ and $v$, so
\begin{align}\label{eqn11}
N(s)=A\cup\{v\}\qquad(s\in S).
\end{align}
Thus $S\in\mathcal C$. Since $N_I(a)=S$ for every $a\in A$, we have
$A\subseteq F_I(S)$. Conversely, each member of $F_I(S)$ has a neighbor
in $S$ and hence belongs to $A\cup\{v\}$ by~\eqref{eqn11}.
Since $w_0\in N_I(v)\setminus S$, we have $F_I(S)=A$.
Since $|A|=|S|$, Lemma~\ref{lem3.2}(i) applied to any $a\in A$ shows
that $A$ is independent and $I'=(I\setminus S)\cup A$ is a minimum
independent dominating set.

The class $S$ is no longer counted, since $v\notin I'$. By (I2),
$\kappa(I')\ge\kappa(I)$, so some class $C$ is newly counted. Its neighborhood cannot
meet $I'\setminus I=A$, since $A\subseteq N(S)$ and the distinct classes
$C$ and $S$ have disjoint neighborhoods. Thus $N(C)\subseteq I'$ would
imply $N(C)\subseteq I$, contrary to the choice of $C$. Hence $C\subseteq I'$.
Since $C$ was not counted for $I$, the all-or-none property gives
$C\subseteq I'\setminus I=A$, and so $C=A$ by size.
The vertices in $A$ therefore have one further common
neighbor $u$ outside $S$. As $N_I(a)=S$ for $a\in A$, we have $u\in J$.
Since $I$ dominates $u$, its $\Delta-1$ neighbors in $A$ leave room for
exactly one neighbor $u'$ in $I$.
Consequently
\begin{align}\label{eqn12}
u\in J_1,\qquad N(u)=A\cup\{u'\}.
\end{align}
By~\eqref{eqn11}, $v$ is the only vertex of $J_\Delta$ adjacent to
all of $S$. Thus $Y(a)=\{v\}$ for every $a\in A$, which together
with~\eqref{eqn12} gives~\eqref{eqn10}.

For~\eqref{eqn9}, put $L=X(v)\cap J_1$ and $D=\{u,v\}$. Since
$N(v)\subseteq I$, $D$ is independent. Now $|N_I(D)|$ is $\Delta$
if $u'\in N_I(v)$ (that is, if $u\in L$) and $\Delta+1$ otherwise.
Hence~\eqref{eqn7} gives $|W_D|+|L\cap\{u\}|\ge\Delta-1$.
As $W_D$ avoids $D\cup A$, no vertex of $W_D$ has a neighbor in $S$ by~\eqref{eqn11}.
Thus $\emptyset\ne N_I(z)\subseteq\{w_0,u'\}$ for every $z\in W_D$.
Vertices of $W_D$ not adjacent to $u'$ belong to $L\setminus\{u\}$.
The vertex $u'$ sees all of $\{u\}\cup Y(u)$. This set is disjoint
from $W_D$, since $u\in D$ and each target has $\Delta>2$ neighbors in $I$.
Thus at most $\Delta-1-|Y(u)|$ vertices of $W_D$ see $u'$, and
\begin{align}
\Delta-1\le |W_D|+|L\cap\{u\}|
 \le |L|+\Delta-1-|Y(u)|, \notag
\end{align}
which proves~\eqref{eqn9}. \qed

\bigskip

We next give sufficient conditions for the existence of the $\Delta-1$ vertices
in Lemma~\ref{lem3.3}. The common neighbor obtained in that lemma will be used
in the discharging argument.

\begin{lem}\label{lem3.4}
Let $I$ be an extremal set and let $v\in J_\Delta$. Suppose that
\begin{align}\label{eqn13}
X(v)\cap J_{\rm mid}=\emptyset
\end{align}
and that either
\begin{align}
X(v)\cap J_1=\emptyset \notag
\end{align}
or
\begin{align}\label{eqn14}
X(v)\cap J_1=\{w\}\quad\text{and}\quad |Y(w)|\ge2.
\end{align}
Then $X(v)\setminus J_1$ consists of exactly $\Delta-1$ vertices of
$J_{\Delta-1}$ with a common $I$-neighborhood. These vertices have a
common neighbor $u\in J_1$ such that
\begin{align}\label{eqn15}
|Y(u)|\le |X(v)\cap J_1|\le1,
 \qquad
 \bigcup_{x\in J_{\Delta-1}\cap N(u)}Y(x)=\{v\}.
\end{align}
\end{lem}

\pf Put $S=N_I(v)$ and $L=X(v)\cap J_1$. If $L=\{w\}$, write $a_0$ for
the unique $I$-neighbor of $w$. Since $w\in X(v)$, we have $a_0\in S$.
We distinguish two cases.

\medskip

\noindent\textbf{Case 1.} Some $x\in X(v)$ lies in $J_{\Delta-1}$.

\medskip

Put $U=N_I(x)$. By~\eqref{eqn8}, $F=F_I(U)$ has at least $\Delta-1$
vertices. Since $U\subseteq S$ and $|U|=\Delta-1$, we have
$F\subseteq X(v)\setminus J_\Delta$. By~\eqref{eqn13}, every member
of $F$ has $I$-neighborhood $U$ except possibly $w$ if $L=\{w\}$.
If $F\cap L\ne\emptyset$, then $L=\{w\}$ and $w\in F$. Hence
$a_0\in U$ sees every vertex in $F\cup Y(w)$.
The sets $F$ and $Y(w)$ are disjoint, giving $d(a_0)\ge(\Delta-1)+2$ by~\eqref{eqn14},
a contradiction.

Thus every $s\in U$ sees all of $F$ and $v$, so $|F|=\Delta-1$ and
$N(s)=F\cup\{v\}$. Any other witness for $v$ must have its
$I$-neighborhood in the singleton $S\setminus U$, and hence lies
in $J_1$. This gives $F=X(v)\setminus J_1$, and Lemma~\ref{lem3.3}
gives~\eqref{eqn15}.

\medskip

\noindent\textbf{Case 2.} No vertex of $X(v)$ lies in $J_{\Delta-1}$.

\medskip

Put $A=\{v\}\cup(X(v)\setminus L)$. By~\eqref{eqn13}, every member
of $A$ has $\Delta$ neighbors in $S$, and hence has open neighborhood
$S$. Thus $|A|\le\Delta-1$ by the bound on class size. On the other
hand, $|A|+|L|=1+|X(v)|\ge\Delta$ by Lemma~\ref{lem3.2}(i). Since $|L|\le1$,
we have $L=\{w\}$ and $A\in\mathcal C$. In particular,
$N(a_0)=A\cup\{w\}$, as these are already $\Delta$ neighbors.

We show that switching $a_0$ and $w$ preserves $\kappa$ and the size
of the last layer but increases $\rho$. Since $N(a_0)=A\cup\{w\}$ and $A\subseteq J_\Delta$,
we have $F_I(\{a_0\})=\{w\}$. By Lemma~\ref{lem3.2}(i),
$I^*=(I\setminus\{a_0\})\cup\{w\}$ is a minimum independent dominating
set. The class $A$ ceases to be counted, since $a_0\in N(A)\setminus I^*$
and $A\cap I^*=\emptyset$. A newly counted class $C$ cannot be contained
in $I^*\setminus I=\{w\}$, so $w\in N(C)\subseteq I^*$. There is at
most one such class by disjointness of the neighborhoods. By (I2),
$\kappa(I^*)\ge\kappa(I)$, so exactly one is gained and $\kappa(I^*)=\kappa(I)$.

Since $w\in N(C)$ and $N_I(w)=\{a_0\}$, at most one member of $C$
lies in $I$. The all-or-none property and $|C|=\Delta-1>1$ give
$C\cap I=\emptyset$. Thus $C$ and $a_0$ account for all $\Delta$
neighbors of $w$. Put $B=N(C)\setminus\{w\}$. Then
\begin{align}\label{eqn16}
N(w)=C\cup\{a_0\},\qquad N(C)=B\cup\{w\}.
\end{align}
Since $N(C)\subseteq I^*$, we have $B\subseteq I\setminus\{a_0\}$
and $|B|=\Delta-1$. Also $B\cap S=\emptyset$, since the distinct
classes $C,A\in\mathcal C$ have disjoint neighborhoods.
Thus $N_I(c)=B$ for every $c\in C$, so $C\subseteq J_{\Delta-1}$.

We claim that some $z\in J_1$ has its $I$-neighbor in $B$. Indeed,
$D=A\cup C$ is independent, as $S$ and $B\cup\{w\}$ are disjoint from
$D$. Since $|N_I(D)|=|S|+|B|=2\Delta-1>|D|$, we may choose $z\in W_D$
by~\eqref{eqn7}. Both $N(a_0)$ and $N(w)$ are contained in $N[D]$,
so $z$ sees neither switched vertex. With $S'=S\setminus\{a_0\}$ we have
\begin{align}
\emptyset\ne T=N_I(z)=N_{I^*}(z)\subseteq S'\cup B. \notag
\end{align}
Each vertex of $T$ sees $z$ and all $\Delta-1$ members of $A$ or $C$,
according as it lies in $S'$ or $B$. Hence every vertex other than $z$ with a neighbor in $T$ lies in $A\cup C$.

If $|T|\ge2$, applying~\eqref{eqn8} to $z$ with $I$ and with $I^*$
gives vertices $p\in F_I(T)\setminus\{z\}$ and
$q\in F_{I^*}(T)\setminus\{z\}$. Both have a neighbor in $T$ and hence
lie in $A\cup C$. Every member of $A$ sees $a_0\in I\setminus T$,
so $p\in C$ and $B=N_I(p)\subseteq T$. Every member of $C$ sees
$w\in I^*\setminus T$, so $q\in A$ and $S'=N_{I^*}(q)\subseteq T$.
Since $B\cap S'=\emptyset$, this gives $|T|\ge2(\Delta-1)>\Delta$, a
contradiction. Hence $|T|=1$. Its member lies in $B$, since otherwise
$z\in L=\{w\}$, whereas $w\in N[D]$. This proves the claim.

Finally, $N(a_0)=A\cup\{w\}$ and~\eqref{eqn16} show that the switch
replaces $w$ by $a_0$ in the first layer, moves $A$ from layer $\Delta$
to layer $\Delta-1$ and moves $C$ in the opposite direction. Since
$|A|=|C|$, we have $|J_\Delta(I^*)|=|J_\Delta(I)|$. Thus $I^*$ satisfies
(I1) and (I2), as well as (I3) when $\Delta\ge5$. Every vertex of
$J\setminus(A\cup C\cup\{w\})$ sees neither $a_0$ nor $w$, so its
neighbors in the chosen set are unchanged. Since $Y_I(w)=A$ and all
members of $A$ have the same unique first-layer witness $w$ as $v$,
the only pairs lost in~\eqref{eqn6} are those in $\{w\}\times A$.
The pairs gained include
$\{a_0,z\}\times C$, since $a_0$ sees $w$ and $z$ has its unique
$I^*$-neighbor in $B$. Hence $\rho(I^*)-\rho(I)\ge2|C|-|A|=\Delta-1>0$,
contrary to (I4). \qed

\subsection{Discharging}

Let $I$ be an independent dominating set of $G$ chosen
according to (I1)--(I4), omitting (I3) when $\Delta=4$,
and let $J=V(G)\setminus I$.
Since $i(G)=n-|J|$, to obtain the bound in
Theorem~\ref{theo1.6} it suffices to prove
$(2\Delta-1)|J|\ge 2m$. We express the difference of these two
quantities as a sum over $J$. Assign each $x\in J_r$ the initial charge
\begin{align}\label{eqn17}
c(x)=2\Delta-1-d(x)-r
     =(\Delta-d(x))+(\Delta-1-r).
\end{align}
Indeed, summing $d(x)$ over $x\in J$ counts every edge of $G[J]$
twice and every edge between $I$ and $J$ once. Summing $d_I(x)$
over $J$ counts each edge between $I$ and $J$ once more. Since
$I$ is independent, these two sums together are $2m$. Consequently
\begin{align}
\sum_{x\in J}c(x)=(2\Delta-1)|J|-2m. \notag
\end{align}
If $b\in J_\Delta$, then $d(b)=d_I(b)=\Delta$ and $c(b)=-1$.
Every other $x\in J_r$ starts with nonnegative charge. We shall leave
the term $\Delta-d(x)$ at $x$ and use at most the remaining
$\Delta-1-r$ units to make up the deficit at $J_\Delta$.

Recall that $Y(x)$ is the set of vertices $b\in J_\Delta$ for which
$x$ is a witness, that is, $x\ne b$ and $N_I(x)\subseteq N_I(b)$.
A transfer to a vertex of $Y(x)$ does not require an edge from $x$
to that vertex in $G$. The following three rules describe the
\emph{ordinary transfers} from $x$ to its targets.

\begin{itemize}
\item[(D1)] If $x\in J_r$ (where $2\le r\le\Delta-2$) and
$Y(x)\ne\emptyset$, split $\Delta-1-r$ units equally among
the vertices of $Y(x)$.

\item[(D2)] If $x\in J_1$ and $|Y(x)|\ge2$, split $\Delta-2$ units
equally among the vertices of $Y(x)$.

\item[(D3)] If $x\in J_1$ and $Y(x)=\{a\}$, send $2(\Delta-2)/3$
units from $x$ to $a$.
\end{itemize}

\begin{figure}[htbp]
\centering
\begin{tikzpicture}[x=.82cm,y=.75cm,
  ip/.style={circle,draw,fill=blue!12,minimum size=6mm,inner sep=1pt},
  jp/.style={circle,draw,fill=orange!18,minimum size=6mm,inner sep=1pt}]
  \foreach \i in {1,...,4}{
    \node[ip] (s\i) at (0,{1.1*(2.5-\i)}) {};
    \node[jp] (z\i) at (3.7,{1.1*(2.5-\i)}) {};
  }
  \node[above=5pt,font=\small] at (s1.north) {$U$};
  \node[above=5pt,font=\small] at (z1.north) {$I$-twins};
  \node[jp] (b) at (3.7,-2.7) {$b$};
  \node[jp] (u) at (6.1,0) {$u$};
  \node[ip] (up) at (7.8,0) {$u'$};
  \foreach \i in {1,...,4}{
    \foreach \j in {1,...,4}{\draw[gray!65] (s\i)--(z\j);}
    \draw[gray!65] (s\i)--(b);
    \draw[thick] (z\i)--(u);
  }
  \draw[thick] (u)--(up);
\end{tikzpicture}
\caption{For $\Delta=5$, the additional transfer from $u$ to $b$ is one unit
under (D4) if $|Y(u)|=1$ and three units under (D5) if $Y(u)=\emptyset$.
Blue vertices lie in $I$ and orange vertices in $J$.
The gray edges form a $K_{4,5}$, and the fifth edge at $b$ is omitted.}
\label{fig5}
\end{figure}
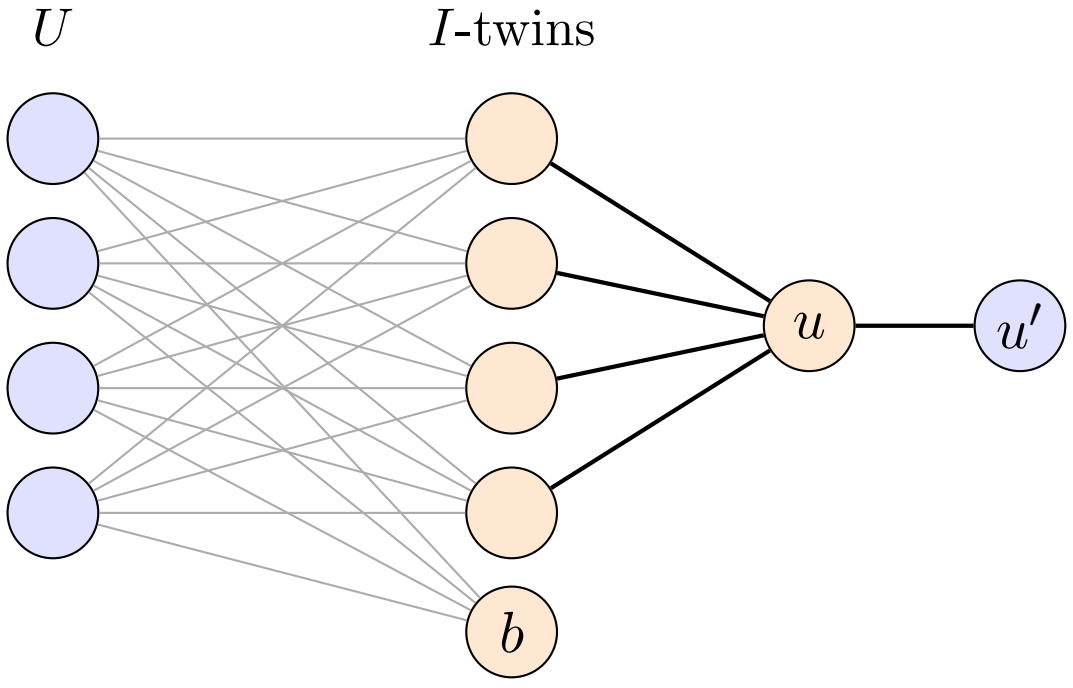

For an \emph{additional transfer} from $x$ to $b$, we require that
\begin{align}\label{eqn18}
\bigcup_{z\in J_{\Delta-1}\cap N(x)}Y(z)=\{b\}.
\end{align}
Here $b$ is determined by the targets of the neighbors of $x$ in
$J_{\Delta-1}$ and need not be a target of $x$ itself (see Figure~\ref{fig5}).

\begin{itemize}
\item[(D4)] If $x\in J_1$, $Y(x)=\{a\}$ and~\eqref{eqn18} holds,
send the remaining $(\Delta-2)/3$ units from $x$ to $b$.

\item[(D5)] If $x\in J_1$, $Y(x)=\emptyset$ and~\eqref{eqn18} holds,
send all $\Delta-2$ units from $x$ to $b$.
\end{itemize}

Whenever (D4) applies, we count the transfer from $x$ to $a$ under (D3)
and the transfer from $x$ to $b$ under (D4) separately, even if $a=b$.
No other transfers are made. Write $f(x)$ for the
\emph{final charge} of $x$, that is, $c(x)$ plus the charge received
minus the charge sent.

\begin{lem}\label{lem3.5}
With the notation above, the following statements hold.
\begin{itemize}
\item[{\rm (i)}] Every vertex of $J$ has nonnegative final charge. In fact,
$f(x)\ge\Delta-d(x)$ for $x\in J\setminus J_\Delta$, and
\begin{align}
\sum_{x\in J}f(x)=(2\Delta-1)|J|-2m. \notag
\end{align}
\item[{\rm (ii)}] If $\Delta=4$ and $b\in J_\Delta$ receives any
transfer from $J_1$, then $f(b)>0$.
\item[{\rm (iii)}] If $\Delta\ge5$, then each $b\in J_\Delta$ receives at
least $3/2$ units unless $\Delta=5$ and $b$ is one of three common
targets of two $I$-twins in $J_2$. In this case
$b$ receives at least $4/3$ units.
\end{itemize}
\end{lem}

\pf Each $x\in J_r$ with $r<\Delta$ sends at most $\Delta-1-r$ units.
Indeed, only (D3) and (D4) can apply simultaneously to the same
vertex, and their transfers sum to $\Delta-2$.
Thus $f(x)\ge\Delta-d(x)$ by~\eqref{eqn17}. All transfers take place
within $J$, so the total charge is unchanged.

Each transfer from $J_1$ is at least $(\Delta-2)/(\Delta-1)$ units.
Indeed, in (D2) we have $|Y(x)|\le\Delta-1$ by Lemma~\ref{lem3.2}(ii),
and in (D3)--(D5) each transfer is at least
$(\Delta-2)/3\ge(\Delta-2)/(\Delta-1)$.
Fix $b\in J_\Delta$. It starts with $-1$ and sends nothing. Two
transfers from $J_1$ suffice, since each is at least $2/3$ for
$\Delta=4$ and at least $3/4$ for $\Delta\ge5$. Suppose then that
$b$ receives at most one such transfer. Each member of $L=X(b)\cap J_1$
sends charge to $b$ under (D2) or (D3), so $|L|\le1$.

Suppose first that $b$ has no witness in $J_{\rm mid}$. If $L=\{x\}$
and $Y(x)=\{b\}$, then $b$ receives $2(\Delta-2)/3$ units under (D3), as required.
Otherwise, by~\eqref{eqn15} of Lemma~\ref{lem3.4}, some $u\in J_1$
satisfies~\eqref{eqn18} with $|Y(u)|\le |L|\le1$. Thus $u$ sends
charge to $b$ under (D4) or (D5). Since $b$ receives at most one
transfer from $J_1$, it receives none under (D2) or (D3). Hence
$L=\emptyset$, so $Y(u)=\emptyset$ and $u$ sends all $\Delta-2$ units
to $b$ under (D5).

It remains to consider the case in which $b$ has a witness in $J_{\rm mid}$.
Choose such a witness $y$ with $d_I(y)$ as small as possible.
Put $r=d_I(y)$, $S=N_I(y)$ and $F=F_I(S)$. By~\eqref{eqn8}, $|F|\ge r$.
Each member of $F$ is a witness for $b$, since
$S\subseteq N_I(b)$ and $r<\Delta$. Except for at most one vertex
in $J_1$, each has $I$-neighborhood $S$ by the minimality of $r$.
If $F$ meets $J_1$, let $a$ be the unique $I$-neighbor of the vertex
in $F\cap J_1$. Otherwise, choose any $a\in S$. In either case,
$a\in S$ sees all of $F$.
For each $z\in F$, the vertex $a$ also sees all of $Y(z)$, which is disjoint
from $F$. Consequently $|Y(z)|\le\Delta-|F|\le\Delta-r$. By (D1), each
$z\in F\setminus J_1$ sends $b$ at least
\begin{align}
\frac{\Delta-1-r}{\Delta-r}=1-\frac1{\Delta-r}\ge\frac12 \notag
\end{align}
of a unit. If $z\in F\cap J_1$, then $1\le |Y(z)|\le\Delta-2$.
The ordinary transfer from $z$ to $b$ is $(\Delta-2)/|Y(z)|$ units
under (D2) or $2(\Delta-2)/3$ units under (D3). In either case,
$b$ receives at least one unit from $z$.

Thus $b$ receives at least $3/2$ units if $|F|\ge3$ or $F$ meets $J_1$.
Otherwise $|F|=r=2$ and $F$ consists of two $I$-twins in $J_2$. For $\Delta=4$,
they send at least one unit together, with any transfer from $J_1$
coming in addition. For $\Delta\ge6$, each sends at least $3/4$.
For $\Delta=5$, each divides two units among at most three common
targets. Thus the pair sends at least two units to $b$ unless there
are three targets, in which case it sends $4/3$. \qed

\bigskip

Vertices in $J_{\Delta-1}$ may have final charge zero. To deal with
components of $G[J]$ consisting of a single edge between two such
vertices, we shall need the following lemma both here and in Section~4.

\begin{lem}\label{lem3.6}
Let $A\subseteq I$ and $Z\subseteq J$ be such that every component
of $G[Z]$ is a single edge. Then we can choose exactly one end of
each edge of $G[Z]$ to form a set $T$ such that
\begin{align}
|A\setminus N_I(T)|\le\sum_{a\in A}2^{-d_Z(a)}. \notag
\end{align}
\end{lem}

\pf We proceed by induction on the number of edges of $G[Z]$.
If $Z=\emptyset$, take $T=\emptyset$. Both sides are then $|A|$.
Otherwise, let $uv$ be an edge of $G[Z]$ and put $Z'=Z\setminus\{u,v\}$.
For $x\in\{u,v\}$, let $A_x=A\setminus N(x)$. We claim that
\begin{align}
\sum_{a\in A_u}2^{-d_{Z'}(a)}+\sum_{a\in A_v}2^{-d_{Z'}(a)}
\le 2\sum_{a\in A}2^{-d_Z(a)}. \notag
\end{align}
Indeed, a vertex $a\in A$ adjacent to neither $u$ nor $v$ contributes
$2^{-d_Z(a)}$ to each sum on the left. If $a$ is adjacent to just one
of $u$ and $v$, it occurs in only one sum but contributes
$2^{-d_{Z'}(a)}=2\cdot 2^{-d_Z(a)}$. If it is adjacent to both,
it contributes nothing.

Choose the end for which the corresponding sum is smaller, breaking
ties arbitrarily. By symmetry, we may assume that this end is $u$.
By induction applied to $A_u$ and $Z'$, there is a set $T'$ containing
exactly one end of each edge of $G[Z']$ such that
\begin{align}
|A_u\setminus N_I(T')|\le\sum_{a\in A_u}2^{-d_{Z'}(a)}
\le\sum_{a\in A}2^{-d_Z(a)}. \notag
\end{align}
Taking $T=T'\cup\{u\}$ proves the lemma, since
$A\setminus N_I(T)=A_u\setminus N_I(T')$. \qed

\bigskip

We are now ready to prove Theorem~\ref{theo3.1}.

\bigskip

\noindent\textbf{Proof of Theorem~\ref{theo3.1}.}
Since $n$, $m$ and $i(G)$ are additive over the components of $G$,
it suffices to prove the bound and characterize equality when $G$ is connected.
For $G=K_1$, both sides are $1$.
We may therefore assume that $G$ has an edge.

Set $\Delta=4$, choose an extremal set $I$ and put $J=V(G)\setminus I$.
By Lemma~\ref{lem3.5}(i),
\begin{align}
7|J|-2m=\sum_{x\in J}f(x)\ge0. \notag
\end{align}
Since $i(G)=n-|J|$, this proves the bound. Assume henceforth that
equality holds. Then $f(x)=0$ for every $x\in J$, since all summands
are nonnegative. This holds for every extremal set $I$.

For each $x\in J\setminus J_4$, we have $0\le4-d(x)\le f(x)=0$
by Lemma~\ref{lem3.5}(i), so $d(x)=4$.
Every vertex of $J_4$ also has degree four, since it has four neighbors in $I$.
By Lemma~\ref{lem3.5}(ii), no vertex of $J_4$ receives charge from $J_1$.
Hence each vertex of $J_1$ would keep its two initial units, contrary
to equality. Thus $J_1=\emptyset$ and $\rho(I)=0$.

Consider any $x\in J_2$ and put $S=N_I(x)$, $A=F_I(S)$ and $T=Y(x)$.
Since $J_1=\emptyset$, every member of $A$ has $I$-neighborhood $S$
and target set $T$. By~\eqref{eqn8}, $|A|\ge2$. Each member of $A$
must send its one initial unit by (D1), so $T\ne\emptyset$. Each
$b\in T$ receives $|A|/|T|$ units from $A$ and exactly one unit in
total. Thus $|A|\le|T|$. Every $s\in S$ sees all of $A\cup T$, whence
$|A|+|T|\le4$. It follows that
\begin{align}\label{eqn19}
|A|=|T|=2,\qquad N(s)=A\cup T\quad(s\in S).
\end{align}
Conversely, every $b\in J_4$ belongs to such a set $T$, since only
vertices of $J_2$ can send charge and $b$ receives one unit.

By Lemma~\ref{lem3.2}(iii), $I'=(I\setminus S)\cup A$ is a minimum
independent dominating set with $\kappa(I')=\kappa(I)$. Thus $I'$ satisfies
(I1)--(I2). Since $\Delta=4$, we omit (I3), and (I4) gives
$0\le\rho(I')\le\rho(I)=0$. Hence $I'$ is also extremal.

For $s\in S$, we have $N_{I'}(s)=A$ by~\eqref{eqn19}. Applying
\eqref{eqn19} to $s\in J_2(I')$ with $A$ in the role of $S$ shows that
the two vertices of $A$ also have identical open neighborhoods.
Thus, for every extremal set $I$, each vertex in $J_2\cup N_I(J_2)$
has degree four and shares its open neighborhood with another vertex.
In particular, the two vertices of $A$ form one such pair and those of $S$ form another.

We next show that $J_3=\emptyset$. Each vertex of $J_3$ has just one
neighbor in $J$. This neighbor cannot lie in $J_2$, since then both
members of the corresponding pair $A$ would be neighbors. Nor can it
lie in $J_4$, whose vertices have all their neighbors in $I$.
Thus $G[J_3]$ consists of disjoint edges covering $J_3$. Apply
Lemma~\ref{lem3.6} to $I$ and $J_3$, and let $D$ be the set
of ends so obtained. Since $2^r\ge r+1$ for every nonnegative integer
$r$, we have $1-2^{-r}\ge r/(r+1)\ge r/5$ for $0\le r\le4$.
Each vertex of $J_3$ has three neighbors in $I$, so
\begin{align}
|N_I(D)|\ge\sum_{a\in I}(1-2^{-d_{J_3}(a)})
\ge\frac15\sum_{a\in I}d_{J_3}(a)=\frac35|J_3|. \notag
\end{align}
On the other hand, $D$ is independent and dominates $J_3$.
Every vertex of $J_2\cup J_4$ belongs to some $A\cup T$ as in~\eqref{eqn19}
and has a neighbor in the corresponding set $S$. Since $N(s)=A\cup T$
for each $s\in S$, no vertex of $S$ has a neighbor in $D\subseteq J_3$.
Thus each vertex of $J_2\cup J_4$ retains a neighbor in $I\setminus N_I(D)$,
so $W_D=\emptyset$. By~\eqref{eqn7},
$3|J_3|/5\le |N_I(D)|\le |D|=|J_3|/2$, which forces $J_3=\emptyset$.

Finally, for any $b\in J_4$, choose $S,A,T$ with $b\in T$ and make
the same switch to $I'$. Since $N(b)\subseteq I$ and $S\subseteq N(b)$,
we have $N_{I'}(b)=N(b)\setminus S$, of size two. Since $I'$ is
extremal and $b\in J_2(I')$, the property proved for $J_2\cup N_I(J_2)$
applies to $b$ and its two $I'$-neighbors. Each has degree four and
shares its open neighborhood with another vertex. The two vertices in
$S$ are already paired by~\eqref{eqn19}.
Every vertex of $I$ has a neighbor in $J_2\cup J_4$, since $I$ is
independent and $G$ is connected with an edge.

Consequently all vertices have degree four, and every class of
vertices with identical open neighborhoods has at least two members.
As shown in Subsection~3.1, each class is independent
and has at most three members (four would give a $K_{4,4}$-component).
Between two classes, one edge forces all possible edges, because both
endpoints may be replaced by any member of their respective classes.
Thus the four neighbors of each vertex are partitioned into whole
classes of sizes two or three. The only such partition of four is
$2+2$. Every class appears in a neighborhood, so every class has size
two and is joined to exactly two others. The simple graph on the
classes, joining two whenever an edge runs between them, is connected
because $G$ is connected. Being $2$-regular, it is a cycle $C_t$ for
some $t\ge3$. Hence $G\cong C_t[\overline{K_2}]$.

By the all-or-none property, an independent dominating set of $G$
is a union of whole classes. The corresponding vertices of $C_t$ form
an independent dominating set, since precisely consecutive classes
are joined. Conversely, an independent dominating set of $C_t$ gives
one of $G$ by taking both vertices of each selected class.
Lemma~\ref{lem2.2} now gives
$i(G)=2\lceil t/3\rceil$. Since $n=2t$ and $m=4t$, the equality we
require is
\begin{align}
2\lceil t/3\rceil=2t-8t/7=6t/7. \notag
\end{align}
Thus $7\lceil t/3\rceil=3t$, so $7\mid t$. Also
$3t/7=\lceil t/3\rceil\le(t+2)/3$ gives $9t\le7t+14$, or $t\le7$.
Since $t\ge3$, this forces $t=7$, and hence $G\cong H_4$.
Conversely, for $G=H_4$, we have $i(H_4)=2\lceil 7/3\rceil=6=14-2\cdot28/7$
(see Figure~\ref{fig1}(b)). Since $K_1$ also attains equality, additivity
gives both directions for arbitrary $G$. \qed

\section{The case \ensuremath{\Delta\ge5}}

In this section, we apply Lemmas~\ref{lem3.5} and~\ref{lem3.6} to strengthen
the bound in~\eqref{eqn1} for $\Delta\ge5$. We then complete the proof of
Theorem~\ref{theo1.6}.

\begin{theo}\label{theo4.1}
Let $\Delta\ge5$ be an integer. If $G$ is a graph of order $n$ and
size $m$, with $\Delta(G)\le\Delta$ and no $K_{\Delta,\Delta}$-component, then
\begin{align}\label{eqn20}
i(G)\le n-\frac{m}{\Delta-\frac{5}{9}}.
\end{align}
\end{theo}

Note that we do not attempt to optimize the constant $5/9$ in~\eqref{eqn20}.
We believe that a more refined analysis could yield a larger constant.
In view of the length of this paper, however, we prefer the simpler proof given below.

Let $\Delta$ and $G$ be as in Theorem~\ref{theo4.1}.
Choose an extremal set $I$ and put $J=V(G)\setminus I$.
For $x\in J$, let $t(x)=\Delta-d_I(x)$ and $\eta(x)=\Delta-d(x)$.
By~\eqref{eqn17} and Lemma~\ref{lem3.5},
\begin{align}\label{eqn21}
c(x)=t(x)-1+\eta(x)=d_J(x)-1+2\eta(x),\qquad
\sigma=\sum_{x\in J}c(x)=(2\Delta-1)|J|-2m\ge0.
\end{align}
Since $i(G)=n-|J|$, the bound~\eqref{eqn20} is equivalent to
$2m\le(2\Delta-1-1/9)|J|$, that is, $|J|\le9\sigma$.

Let $J^+=\{x\in J:c(x)>0\}$ and $J^-=\{x\in J:c(x)<0\}$.
By~\eqref{eqn21}, $c(x)<0$ if and only if $d_J(x)=\eta(x)=0$,
that is, if and only if $d_I(x)=\Delta$. Thus $J^-=J_\Delta$, and every
vertex of $J^-$ has initial charge $-1$ and is isolated in $G[J]$.
Similarly, $c(x)=0$ if and only if
$d_J(x)=1$ and $\eta(x)=0$. We call such a vertex a \emph{zero-charge leaf}.
Let $Z$ consist of the zero-charge leaves adjacent to another zero-charge leaf
and put $Q=J\setminus Z$. Thus $G[Z]$ consists of disjoint edges,
no edge joins $Z$ to $Q$, and every zero-charge leaf in $Q$ has
its unique $J$-neighbor in $J^+$.
For $x\in J^+$, let $\ell(x)$ count these leaves adjacent to $x$. Thus
\begin{align}
|Q|=|J^-|+\sum_{x\in J^+}(1+\ell(x)),\qquad
\sum_{x\in J^+}c(x)=\sigma+|J^-|. \notag
\end{align}

Set $U=\{x\in J^+:\ell(x)>0,\ Y(x)\ne\emptyset\}$. If $x\in U$,
then each $b\in Y(x)$ sees every vertex of $N_I(x)$, so $N_I(U)\subseteq N_I(J^-)$.
Moreover, if
$\ell(x)=t(x)$, the component of $x$ in $G[J]$ is a star with
$\ell(x)$ leaves, since $d_J(x)\le t(x)$. For $j=3,4$, put
$U_j=\{x\in U:\ell(x)=t(x)=j\}$. The next lemma uses both observations.

\begin{lem}\label{lem4.2}
Let $\beta(x)=0$ for $x\in J^+\setminus U$. For $x\in U$, let
$\beta(x)=d_I(x)$, increased by $4/3$ if $x\in U_3$ and by $1/2$
if $x\in U_4$. Then
\begin{align}
\frac{11}{8}|Z|\le \frac{\sigma+|Q|}{2}-\sum_{x\in J^+}\beta(x). \notag
\end{align}
\end{lem}

\pf Extend $J^-$ together with all zero-charge leaves in $Q$ to a maximal
independent set $R$ of $G[Q]$. This is possible since no two of these
vertices are adjacent. By maximality, $R$ dominates $Q$. Each vertex
of $U$ has a zero-charge leaf in $R$ as a neighbor, so $R\cap U=\emptyset$.
For $j=3,4$ and $x\in U_j$, we have $j=\ell(x)\le d_J(x)\le t(x)=j$.
Thus the component of $G[J]$ containing $x$ is a star with center $x$
and $j$ zero-charge leaves. Let $L$ be the set of leaves of all these
stars. Since the stars are distinct components of $G[Q]$ and their
leaves belong to $R$, we have $L\subseteq R$ and $|L|=3|U_3|+4|U_4|$.

Start with $D=R\setminus L$ and $L'=L$. Process the stars one at a
time. For each star, add either its center or all its leaves to $D$
and remove its leaves from $L'$. To decide which vertices to add,
assign each $a\in N_I(D)$ the weight $h(a)=0$ and each
$a\in I\setminus N_I(D)$ the weight $h(a)=2^{-d_Z(a)}(2/3)^{d_{L'}(a)}$.
Write $h_0(a)$ for the initial weight of $a$ and put
\begin{align}
\Phi=|D|+\sum_{a\in I}h(a). \notag
\end{align}
Thus initially
$\Phi=|R|-|L|+\sum_{a\in I}h_0(a)$.

Consider a star with center $x\in U_j$ and leaf set $F$.
Let $H$ be the sum of the current weights of the vertices in
$N_I(F)\setminus N_I(D)$, counting each such vertex only once.
Since $(j-1)(2/3)^j=16/27$ for $j=3,4$, the following rule limits
the increase in $\Phi$ to at most $j-16/27$.
If $H\ge16/27$, add all $j$ leaves to $D$. The vertices counted
in $H$ are now dominated, and the weights of all other undominated
vertices are unchanged. Thus the change in $\Phi$ is $j-H\le j-16/27$.

If $H<16/27$, add $x$ to $D$. When we remove $F$ from $L'$, the
weight of each still undominated vertex $a$ is multiplied by
$(3/2)^{d_F(a)}$. Only vertices counted in $H$ can gain weight,
and $d_F(a)\le j$. Thus the change in $\Phi$ is at most
\begin{align}
1+\bigl((3/2)^j-1\bigr)H
\le 1+\bigl((3/2)^j-1\bigr)\frac{16}{27}
=j-\frac{16}{27}. \notag
\end{align}

After all the stars have been processed, $L'=\emptyset$. Summing
the bounds on the changes in $\Phi$ and using $|L|=3|U_3|+4|U_4|$ gives
\begin{align}
|D|+\sum_{a\in I\setminus N_I(D)}2^{-d_Z(a)}
\le |R|+\sum_{a\in I}h_0(a)-\frac{16}{27}(|U_3|+|U_4|). \notag
\end{align}
Applying Lemma~\ref{lem3.6} with $A=I\setminus N_I(D)$,
we can choose one end of each edge of $G[Z]$
to form a set $T$ such that
\begin{align}
|I\setminus N_I(D\cup T)|\le\sum_{a\in I\setminus N_I(D)}2^{-d_Z(a)}. \notag
\end{align}
On each of the chosen stars, $D$ contains either the center alone or
all the leaves. On the other components of $G[Q]$, $D$ agrees with $R$.
Thus $D$ is independent and dominates $Q$. Since $G[Z]$ consists of
disjoint edges, $T$ is independent and dominates $Z$.
As no edge joins $Q$ to $Z$, the set
$D\cup T$ is independent and dominates $J$. Hence $W_{D\cup T}=\emptyset$
and~\eqref{eqn7} gives $|N_I(D\cup T)|\le |D|+|Z|/2$. Adding this
to the bound on $|I\setminus N_I(D\cup T)|$ gives
$|I|\le \Phi+|Z|/2$. Substituting the upper bound on the final
value of $\Phi$ and rearranging, we obtain
\begin{align}
\sum_{a\in I}(1-h_0(a))\le |R|+\frac{|Z|}{2}
-\frac{16}{27}(|U_3|+|U_4|). \notag
\end{align}

To obtain a lower bound on the left side, put
$P_0=(R\setminus L)\cup U$. Since $N_I(U)\subseteq N_I(J^-)$ and
$J^-\subseteq R\setminus L$, we have $N_I(P_0)=N_I(R\setminus L)$.
Fix $a\in I$. Since $P_0$, $Z$ and $L$ are pairwise disjoint,
$d_{P_0}(a)+d_Z(a)+d_L(a)\le d(a)\le\Delta$.
Take $d_{P_0}(a)$ copies of $0$, $d_Z(a)$ copies of $2^{-\Delta}$
and $d_L(a)$ copies of $(2/3)^\Delta$, and add enough copies of $1$
to obtain $\Delta$ numbers. Their geometric mean is $h_0(a)$.
Indeed, it is zero if $a\in N_I(P_0)$ and
$2^{-d_Z(a)}(2/3)^{d_L(a)}$ otherwise.
Thus the arithmetic--geometric mean inequality gives
\begin{align}
\Delta(1-h_0(a))\ge d_{P_0}(a)+(1-2^{-\Delta})d_Z(a)
 +(1-(2/3)^\Delta)d_L(a). \notag
\end{align}
Each vertex $x\in Z\cup L$ is a zero-charge leaf, so $d_I(x)=\Delta-1$.
Summing over $a\in I$ counts each $x\in P_0$ exactly $d_I(x)$ times.
Since $R\cap U=\emptyset$ and $L\subseteq R$, we have
\begin{align}
\sum_{x\in P_0}d_I(x)=\sum_{x\in R}d_I(x)+\sum_{x\in U}d_I(x)-(\Delta-1)|L|. \notag
\end{align}
Combining these estimates with the upper bound on $\sum_{a\in I}(1-h_0(a))$
gives
\begin{align}
&\sum_{x\in R}d_I(x)+\sum_{x\in U}d_I(x)
 +(\Delta-1)(1-2^{-\Delta})|Z|-(\Delta-1)(2/3)^\Delta|L| \notag\\
&\qquad\le \Delta|R|+\frac{\Delta}{2}|Z|
 -\frac{16\Delta}{27}(|U_3|+|U_4|). \notag
\end{align}
Since $\Delta|R|-\sum_{x\in R}d_I(x)=\sum_{x\in R}t(x)$ and
$|L|=3|U_3|+4|U_4|$, collecting terms gives
\begin{align}
\left((\Delta-1)(1-2^{-\Delta})-\frac{\Delta}{2}\right)|Z|
 +\sum_{x\in U}d_I(x)+\sum_{j=3}^4g_j|U_j|
 \le \sum_{x\in R}t(x), \notag
\end{align}
where $g_j=16\Delta/27-j(\Delta-1)(2/3)^\Delta$ for $j=3,4$.

Since $\Delta\ge5$, we have
\begin{align}
(\Delta-1)(1-2^{-\Delta})-\frac{\Delta}{2}
\ge \frac{31}{32}(\Delta-1)-\frac{\Delta}{2}
=\frac{15\Delta-31}{32}\ge\frac{11}{8}. \notag
\end{align}
The ratio of successive terms of $(\Delta-1)(2/3)^\Delta$ is
$2\Delta/(3(\Delta-1))<1$. Since $16\Delta/27$ increases with $\Delta$,
both $g_3$ and $g_4$ are minimized at $\Delta=5$. Hence
\begin{align}
g_3&\ge \frac{80}{27}-3\cdot4\left(\frac23\right)^5
 =\frac{112}{81}>\frac43, \notag\\*
g_4&\ge \frac{80}{27}-4\cdot4\left(\frac23\right)^5
 =\frac{208}{243}>\frac12. \notag
\end{align}
By the definition of $\beta$, it follows that
\begin{align}
\frac{11}{8}|Z|+\sum_{x\in J^+}\beta(x)
=\frac{11}{8}|Z|+\sum_{x\in U}d_I(x)+\frac43|U_3|+\frac12|U_4|
 \le \sum_{x\in R}t(x). \notag
\end{align}

Since no edge joins $Q$ to $Z$, we have $\sum_{x\in Q}d_J(x)=2|E(G[Q])|$.
Also, $c(x)=0$ for every $x\in Z$. Summing~\eqref{eqn21} over $Q$ gives
\begin{align}
\sigma=\sum_{x\in Q}c(x)
=2|E(G[Q])|-|Q|+2\sum_{x\in Q}\eta(x). \notag
\end{align}
Since $R$ is an independent subset of $Q$, the sum $\sum_{x\in R}d_J(x)$
counts each edge of $G[Q]$ at most once. Using $\eta(x)\ge0$, we obtain
\begin{align}
\sum_{x\in R}t(x)=\sum_{x\in R}d_J(x)+\sum_{x\in R}\eta(x)
\le |E(G[Q])|+\sum_{x\in Q}\eta(x)=\frac{\sigma+|Q|}{2}, \notag
\end{align}
which proves the lemma. \qed

\bigskip

For $x\in J^+$, put $w_x=1+\ell(x)-8\beta(x)/15$. In view of
Lemma~\ref{lem4.2}, it remains to estimate $|J^-|+\sum_{x\in J^+}w_x$.

\begin{lem}\label{lem4.3}
We have $3\bigl(|J^-|+\sum_{x\in J^+}w_x\bigr)\le19\sigma$.
\end{lem}

\pf Assign each $x\in J^+$ a budget of $19c(x)-3w_x$ units. We shall
show that these budgets suffice to send at least $22$ units to each $b\in J^-$.

First, suppose that $x\in J^+$ has a target. We claim that $w_x\le7c(x)/5$.
If $\ell(x)=0$, then $w_x=1$ and $c(x)\ge1$. Otherwise $x\in U$.
Put $k=t(x)$. Since $1\le\ell(x)\le d_J(x)\le k$, the case $k=1$
would force $d_J(x)=1$ and $\eta(x)=0$, contrary to $c(x)>0$.
Thus $k\ge2$. As $c(x)\ge k-1$, it suffices to prove
$w_x\le7(k-1)/5$, or equivalently
\begin{align}
\beta(x)+\frac{15}{8}(k-\ell(x))\ge\frac34(6-k). \notag
\end{align}
For $k=2$ or $k\ge5$, this follows from
$\beta(x)\ge d_I(x)=\Delta-k\ge\max\{1,5-k\}$.
For $k=3,4$, the right side exceeds $5-k$ by $(k-2)/4\le1/2$.
If $\ell(x)<k$, the second term on the left is at least $15/8$.
If $\ell(x)=k$, then $x\in U_k$ and $\beta(x)\ge d_I(x)+1/2$.
This proves the claim.

Consequently $19c(x)-3w_x\ge(74/5)c(x)>(44/3)c(x)$.
Multiply each transfer from $x$ under (D1)--(D4) by $44/3$.
This stays within the budget because the original transfers total at most
$c(x)$ by Lemma~\ref{lem3.5}(i).

If $x\in J^+$ has no target, then $w_x\le1+t(x)\le c(x)+2$, so
$19c(x)-3w_x\ge16c(x)-6>0$. Only (D5) can apply to $x$,
in which case $c(x)\ge\Delta-2\ge3$ and the budget is at
least $42$. Send $22$ units to its recipient in this case and nothing otherwise.

Every vertex that sends charge under (D1)--(D5) belongs to $J^+$.
If $b\in J^-$ receives a transfer under (D5), it already receives
$22$ units. Otherwise Lemma~\ref{lem3.5}(iii)
gives at least $(44/3)(3/2)=22$ units, except possibly for the three
common targets of a pair of $I$-twins in $J_2$ when $\Delta=5$.

Consider any such pair $A$. Let $S$ be its common $I$-neighborhood
and $T$ its set of three targets. For each $s\in S$ we have $N(s)=A\cup T$ by
the degree bound. Thus $F_I(S)=A$, since each member of $T$ has five
neighbors in $I$. Two such pairs sharing a vertex would have the same
$S$ and hence both equal $F_I(S)$. Thus distinct pairs are disjoint.

By Lemma~\ref{lem3.2}(iii), $I'=(I\setminus S)\cup A$ is a minimum
independent dominating set with $\kappa(I')=\kappa(I)$ and hence satisfies
(I1) and (I2). Since $N(s)=A\cup T$ for $s\in S$, exactly the vertices
of $T$ leave the last layer. Each zero-charge leaf adjacent to a vertex
in $A$ retains all four of its $I$-neighbors, since none lies in $S$.
Its unique $J$-neighbor is now in $I'$, so the leaf enters $J_5(I')$.
Each such leaf is counted once. By (I3),
\begin{align}
|J^-|=|J_5(I)|\ge |J_5(I')|\ge |J^-|-3+\sum_{x\in A}\ell(x), \notag
\end{align}
so the pair has at most three such leaves.

We claim that $\sum_{x\in A}w_x\le29/9$. If there are no such leaves,
the sum is two. If the pair has one or two such leaves, at least one
vertex of $A$ belongs to $U$, so the sum is at most $4-16/15<29/9$.
With three leaves,
either both vertices belong to $U$ or one belongs to $U_3$. Thus
$\sum_{x\in A}\beta(x)\ge\min\{4,2+4/3\}=10/3$, giving
$\sum_{x\in A}w_x\le5-(8/15)(10/3)=29/9$.

Each $x\in A$ has $c(x)\ge5-1-2=2$, so the combined budget is at least
\begin{align}
19\cdot4-3\cdot\frac{29}{9}=\frac{199}{3}>3\cdot22. \notag
\end{align}
For each such pair $A$, pool the budgets of its two vertices and
replace their previous transfers by a payment of $22$ units to each
$b\in T$. The pairs are disjoint, and their previous transfers under
(D1) went only to their own targets. Thus every $b\in J^-$ receives
at least $22$ units, even if
several pairs have $b$ as a target. Summing, we obtain
\begin{align}
22|J^-|\le\sum_{x\in J^+}(19c(x)-3w_x)
 =19(\sigma+|J^-|)-3\sum_{x\in J^+}w_x, \notag
\end{align}
which gives the desired inequality. \qed

\bigskip

We can now prove Theorems~\ref{theo4.1} and~\ref{theo1.6}.

\bigskip

\noindent\textbf{Proof of Theorem~\ref{theo4.1}.}
Since $|J|=|Q|+|Z|$, multiplying the inequality in Lemma~\ref{lem4.2}
by eight and adding $11|Q|$ gives
\begin{align}
11|J|\le15|Q|+4\sigma-8\sum_{x\in J^+}\beta(x)=15\left(|J^-|+\sum_{x\in J^+}w_x\right)+4\sigma\le99\sigma, \notag
\end{align}
where the equality uses $|Q|=|J^-|+\sum_{x\in J^+}(1+\ell(x))$ and
the definition of $w_x$. The last inequality follows from
Lemma~\ref{lem4.3}, since $5\cdot19+4=99$.
Thus $|J|\le9\sigma$, proving~\eqref{eqn20}. \qed

\bigskip

\noindent\textbf{Proof of Theorem~\ref{theo1.6}.}
Theorems~\ref{theo2.3} and~\ref{theo3.1} settle the cases $\Delta=3$ and $\Delta=4$,
respectively. Suppose that $\Delta\ge5$. Since $5/9-1/2=1/18$, we have
\begin{align}\label{eqn22}
\frac1{\Delta-\frac{5}{9}}-\frac1{\Delta-\frac12}
 =\frac1{18(\Delta-\frac{5}{9})(\Delta-\frac12)}
 >\frac1{18\Delta^2}.
\end{align}
Here both factors in the product are positive and smaller than $\Delta$.
If $m>0$, Theorem~\ref{theo4.1} and~\eqref{eqn22} give
$i(G)\le n-m/(\Delta-5/9)<n-m/(\Delta-1/2)$.
If $m=0$, every vertex is isolated and hence belongs to every dominating set,
so $i(G)=n$. Thus the bound in~\eqref{eqn1} is attained if and only if $G$ is edgeless. \qed

\bigskip

Applying Theorem~\ref{theo4.1} to connected regular graphs, we obtain
the following result, which shows that the bound in
Theorem~\ref{theo1.2} is not sharp for $\Delta\ge5$.

\begin{coro}\label{coro4.4}
For every integer $\Delta\ge5$,
\begin{align}
\sup_H\frac{i(H)}{|V(H)|}\le\frac{9\Delta-10}{18\Delta-10}
       <\frac{\Delta-1}{2\Delta-1}-\frac1{36\Delta}, \notag
\end{align}
where $H$ ranges over all connected $\Delta$-regular graphs other than $K_{\Delta,\Delta}$.
\end{coro}

\pf Let $H$ be a connected $\Delta$-regular graph other than $K_{\Delta,\Delta}$.
Since $2|E(H)|=\Delta |V(H)|$, it follows from Theorem~\ref{theo4.1} that
\begin{align}
\frac{i(H)}{|V(H)|}\le 1-\frac{\Delta}{2(\Delta-\frac59)}
=\frac{9\Delta-10}{18\Delta-10}. \notag
\end{align}
Moreover, multiplying~\eqref{eqn22} by $\Delta/2$ gives
\begin{align}
\frac{\Delta-1}{2\Delta-1}-\frac{9\Delta-10}{18\Delta-10}
=\frac{\Delta}{2}\left(\frac1{\Delta-\frac59}-\frac1{\Delta-\frac12}\right)
>\frac1{36\Delta}. \notag
\end{align}
Taking the supremum over all such graphs $H$ completes the proof. \qed

\bigskip
\bigskip

{\bf Acknowledgements.}
This work was supported by the National Natural Science Foundation of China (No. 12171239).

\section*{Declaration of generative AI use}
\noindent During the preparation of this work, the authors used ChatGPT
to explore the improved bound in Theorem~\ref{theo4.1} for
$\Delta\geq 5$ and to polish the manuscript. The authors take
full responsibility for the accuracy and integrity of this work.

\end{document}